\documentclass[11pt,a4paper]{article}
\usepackage[T1]{fontenc}
\usepackage[utf8]{inputenc}
\usepackage{amsmath,amssymb,amsthm,booktabs,geometry,graphicx,tikz,xcolor,hyperref}
\usepackage{microtype}
\hypersetup{colorlinks=true,linkcolor=blue!45!black,citecolor=blue!45!black,urlcolor=blue!45!black,
pdftitle={Pareto 80/20 Concentration in Pentomino Tiling Codes},
pdfsubject={Pareto bounds and a fixed-order certificate.},
pdfauthor={Alexei Lupanov},pdfkeywords={pentominoes, cyclic gaps, prefix blocks, Pareto concentration}}
\usepackage{fancyhdr}
\usepackage{bookmark}
\hypersetup{bookmarksopen=true,bookmarksopenlevel=1,pdfstartview=FitH}
\newcommand{\articlefooter}{%
  \fancyhf{}
  \renewcommand{\headrulewidth}{0pt}
  \renewcommand{\footrulewidth}{0.25pt}
  \fancyfoot[L]{\small Alexei Lupanov\quad\textbar\quad Pareto 80/20 in Pentomino Codes}
  \fancyfoot[R]{\small\hyperref[sec:intro]{Introduction}\quad\hyperref[sec:xreplay]{Verification}\qquad\thepage}}
\fancypagestyle{plain}{\articlefooter}
\newtheorem{theorem}{Theorem}
\newtheorem{lemma}[theorem]{Lemma}
\newtheorem{proposition}[theorem]{Proposition}
\newtheorem{corollary}[theorem]{Corollary}
\theoremstyle{definition}
\newtheorem{example}[theorem]{Example}

\newcommand{\C}{\mathcal C}

\title{\bfseries Pareto 80/20 Concentration in Pentomino Tiling Codes\\[3pt]
\large A Four-Letter Boundary Certificate and Sharp Block Bounds}
\author{Alexei Lupanov\\\small ORCID: \href{https://orcid.org/0009-0000-1147-4197}{0009-0000-1147-4197}}
\date{23 December 2026}
\begin{document}
\maketitle
\begin{abstract}
How much information about pentomino tilings suffices to certify a
Pareto 80/20 inequality? For the first-appearance codes of four
rectangles the previously reported minimum share of the longest
fifth of cyclic rank gaps is $80.4431740520\ldots\%$.
We fix 12,166 six-letter prefixes and remove a retrospectively
selected set of 193. For each common alphabet we allow all integer
ranks between the outer edges of the first and last remaining slots
in every nonempty four-letter block. For any 14,153 distinct ranks
in this envelope, the longest 2,830 gaps plus three fifths of the
next cover at least $80.0000498119\%$ of the circle.
An independent verifier covers all $12!$ alphabets using exact
integer ranks, rational weights, fixed ordered ends and reflection
under alphabet reversal. A separate post hoc comparison places the
published support inside this envelope. The comparison establishes
inclusion without reconstructing the family from geometry.
For one previously known order, a separate retrospective certificate
recovers the exact share from 2,831 verified gaps and 6,810 witnessed
ranks, given the count. This check concerns only that order.
Why the actual minimum lies close to $80\%$ remains open.
For arbitrary block widths we also give a linear-time test, after
cutoff selection, for attainment of the occupancy bound.
\end{abstract}

\section{Introduction}\label{sec:intro}
What forces a small fraction of gaps to carry most of the distance?
The four pentomino rectangles give a finite test of this question.
The observable is the distance between successive occupied ranks. It
depends on which words can occur and on how one alphabet orders them.
The previously established exact minimum is documented in the
current public edition \cite{boundaries}. Here we separate the information that certifies a lower bound
from the information needed to attain the minimum.

\begin{figure}[!htbp]
\centering
\includegraphics[width=.98\linewidth]{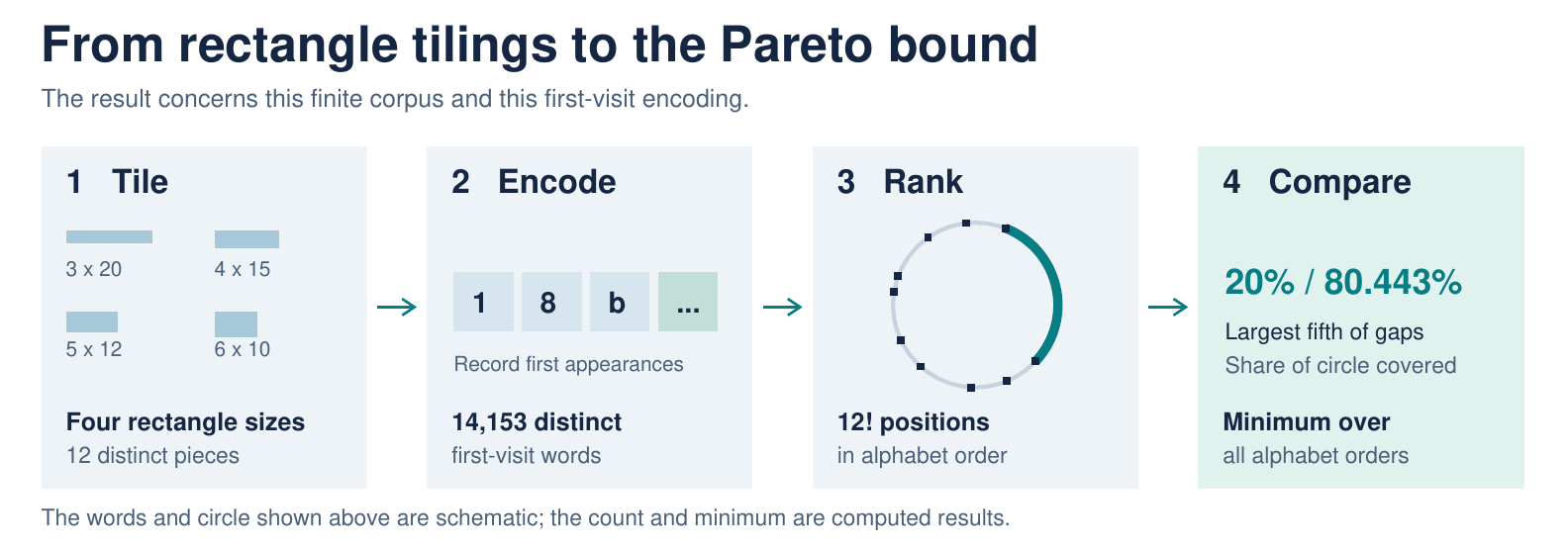}
\caption{Overview of the four stages: tile, encode, rank and compare. The diagram is schematic; the corpus size and the exact minimum are measured results \cite{boundaries}.}
\label{fig:roadmap}
\end{figure}

\paragraph{Context.}
The upper share is the reflected Lorenz curve of gap lengths
\cite{lorenz}. Related problems concern successive points on a circle
\cite{ramshaw} and inequality in random partitions \cite{zbaganu}.
Here no probability law on gaps is imposed. Prefix counts also enter
algorithms for ranking restricted permutations \cite{kagey}. We retain
the ambient ranks of \emph{all} permutations, so every excluded prefix
occupies space on the circle.
\paragraph{Approach.}
We separate three questions. Which prefixes admit a completion?
How large a share follows from the locations of their rank intervals?
When can free points attain that bound? A common alphabet couples all
prefixes. Section~\ref{sec:sharp} treats free offsets.
Section~\ref{sec:results} gives the fixed-family theorem and its
application to the public support. Section~\ref{sec:selective}
certifies one order by matching upper and lower bounds.
No universal 80/20 law is assumed. Figure~\ref{fig:roadmap} summarizes the construction.

\section{Encoding, ranks, and the Pareto functional}
\subsection{The tiling code}
A free pentomino is a connected shape of five unit squares, identified
under translations, rotations and reflections. Let $A$ be the set of
twelve free types (traditionally labelled
$F,I,L,P,N,T,U,V,W,X,Y,Z$). In the data, the symbols
\texttt{0123456789ab} denote $I,L,Y,P,U,V,T,N,F,W,Z,X$, respectively.
Each type occurs once.
All rotations and reflected orientations that fit the board are permitted.
The rectangular boards considered are
\[
 \mathcal B=\{3\times20,\ 4\times15,\ 5\times12,\ 6\times10\}.
\]
Rectangles of area 60 and shorter side 1 or 2 cannot accommodate the
$X$ pentomino. Orientation of each board is fixed as written. The
reading convention is part of the model.

\begin{figure}[!htbp]
\centering
\includegraphics[width=.98\linewidth]{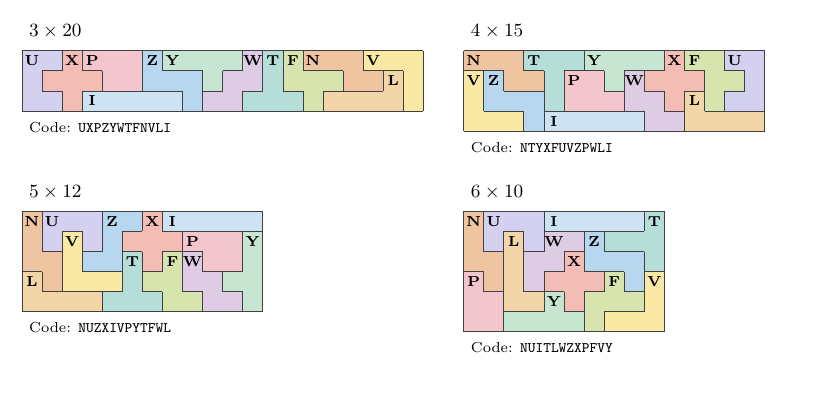}
\caption{Four verified pentomino tilings, one per board size.
Each type occupies exactly five cells. Letters mark the first occupied
cell of each piece in row-major order; reading these letters gives
the displayed code. The examples are drawn from the witnessed tilings
in the current verification deposit \cite{boundaries}.}
\label{fig:tilingexamples}
\end{figure}

Number cells in row-major order. For a placed piece its anchor is the
least-numbered cell it occupies. Since pieces do not overlap, all twelve
anchors are distinct. Ordering the pieces by their anchors gives a word
$w\in\operatorname{Sym}(A)$. Let $\C_B$ be the image of all tilings of
board $B$ under this map and let
\[
 \C=\bigcup_{B\in\mathcal B}\C_B,\qquad N=|\C|.
\]
No equivalence of tilings under a board symmetry is assumed in defining
this image. If two placements yield different words, both words belong
to the support. Conversely, a repeated word is counted once, including
when it occurs on two boards. Figure~\ref{fig:tilingexamples} shows
one verified example on each of the four boards and its associated code.

\begin{figure}[!htbp]
\centering
\includegraphics[width=.98\linewidth]{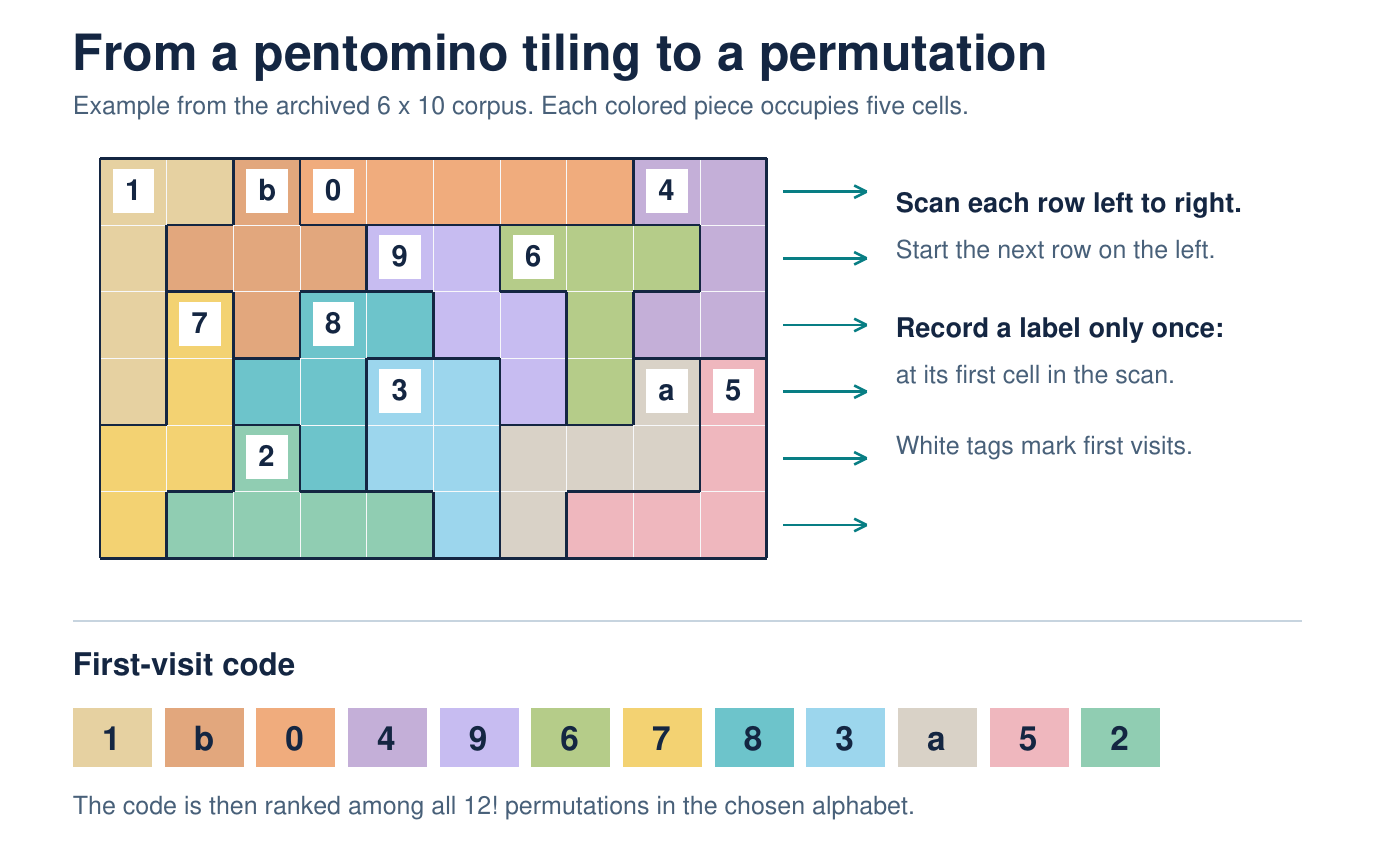}
\caption{An annotated $6\times10$ witness shows the row-by-row scan using the numerical bookkeeping labels. A letter is recorded only at its first encounter \cite{boundaries}.}
\label{fig:scan}
\end{figure}
\begin{figure}[!htbp]
\centering
\includegraphics[width=.96\linewidth]{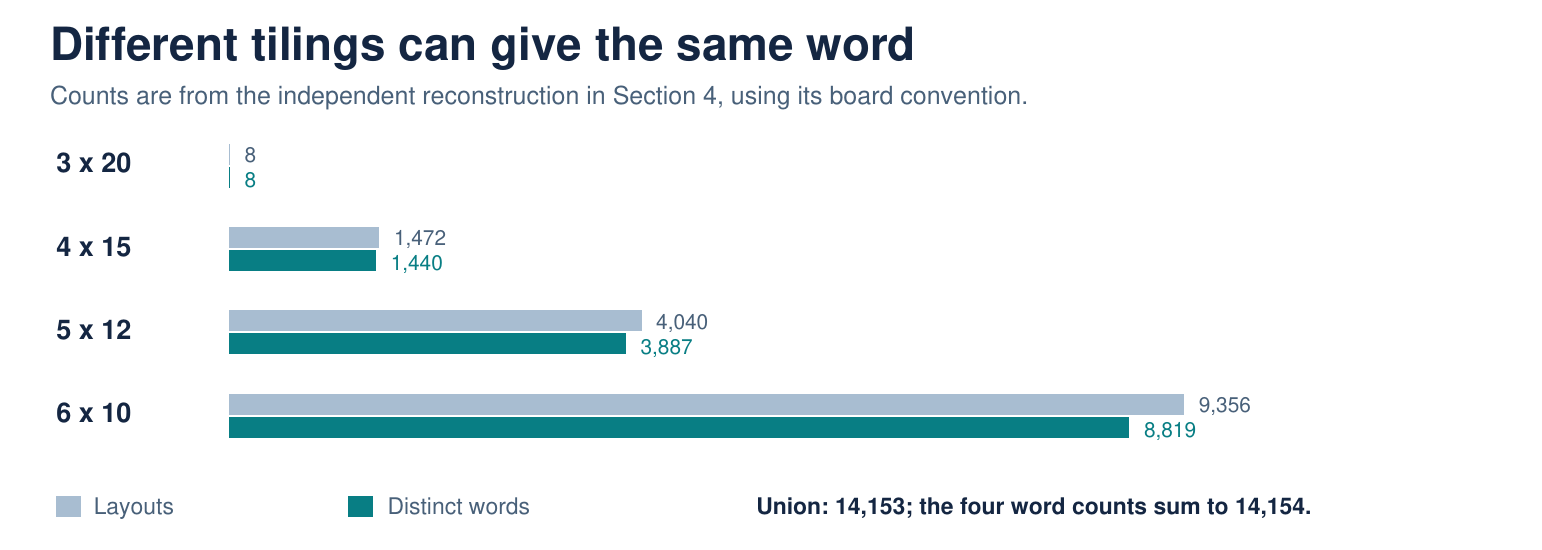}
\caption{Independent reconstruction counts for each board, as reported in Section~4 of the current Reader \cite{boundaries}. Distinct encodings may be fewer than layouts. The four word counts sum to 14,154; removing the cross-board repetition gives the union of 14,153 words.}
\label{fig:layoutstowords}
\end{figure}
\subsection{The cyclic rank functional}
Fix an alphabet order $\pi$ of $A$. The zero-based lexicographic rank of
$w$ in the permutation space is $r_\pi(w)\in\{0,\ldots,R-1\}$, where
$R=12!$. Its Lehmer representation is
\[
 r_\pi(w)=\sum_{j=1}^{12} e_j(w,\pi)(12-j)!,
\]
where $e_j$ counts the symbols not yet used that precede $w_j$ in the
ordered residual alphabet. The ranks of distinct words are distinct.

\begin{figure}[!htbp]
\centering
\includegraphics[width=.99\linewidth]{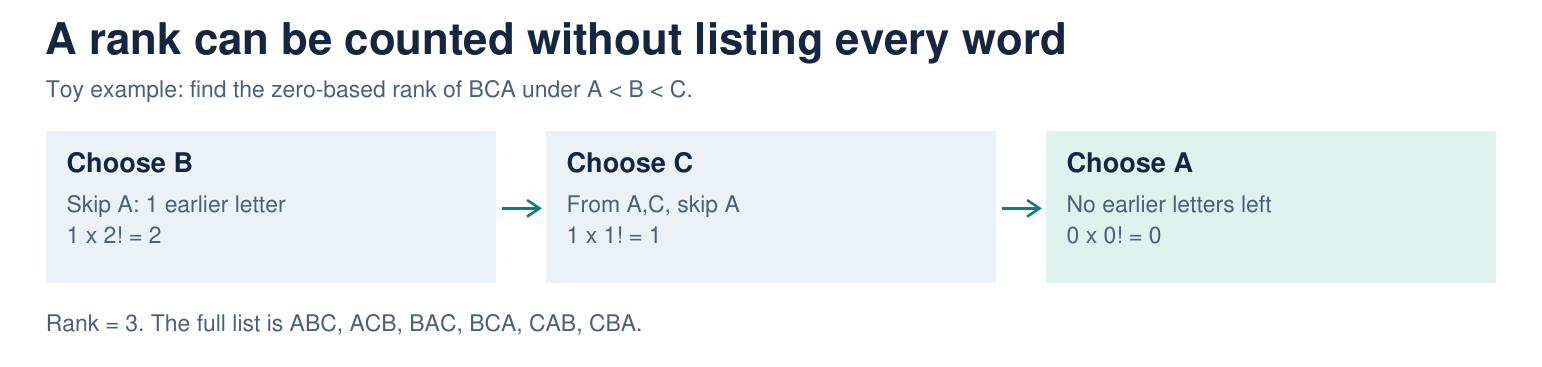}
\caption{Worked factorial rank example for three letters, with each digit counting unused symbols preceding the current letter \cite{boundaries}.}
\label{fig:factorial}
\end{figure}
\begin{figure}[!htbp]
\centering
\includegraphics[width=.98\linewidth]{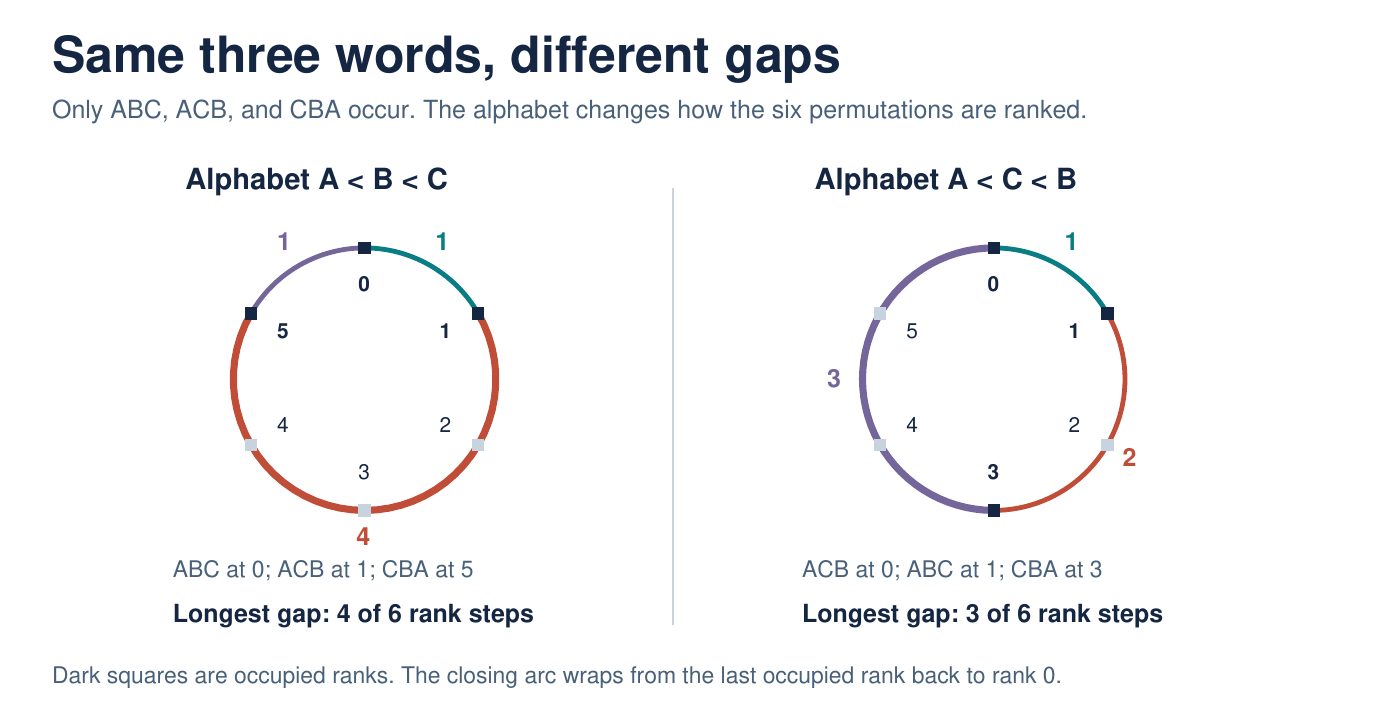}
\caption{A three-symbol example: changing the alphabet changes the rank gaps even though the word set is fixed. Dark squares are occupied ranks; the wrap-around gap is included \cite{boundaries}.}
\label{fig:circle}
\end{figure}

Write them as $a_1<\cdots<a_N$, and set
\[
 g_i=a_{i+1}-a_i\ (i<N),\quad g_N=R+a_1-a_N,\qquad
 \sum_{i=1}^{N}g_i=R.
\]
The closing gap is essential to the cyclic definition (Figure~\ref{fig:circle}).

\begin{figure}[!htbp]
\centering
\includegraphics[width=.84\linewidth]{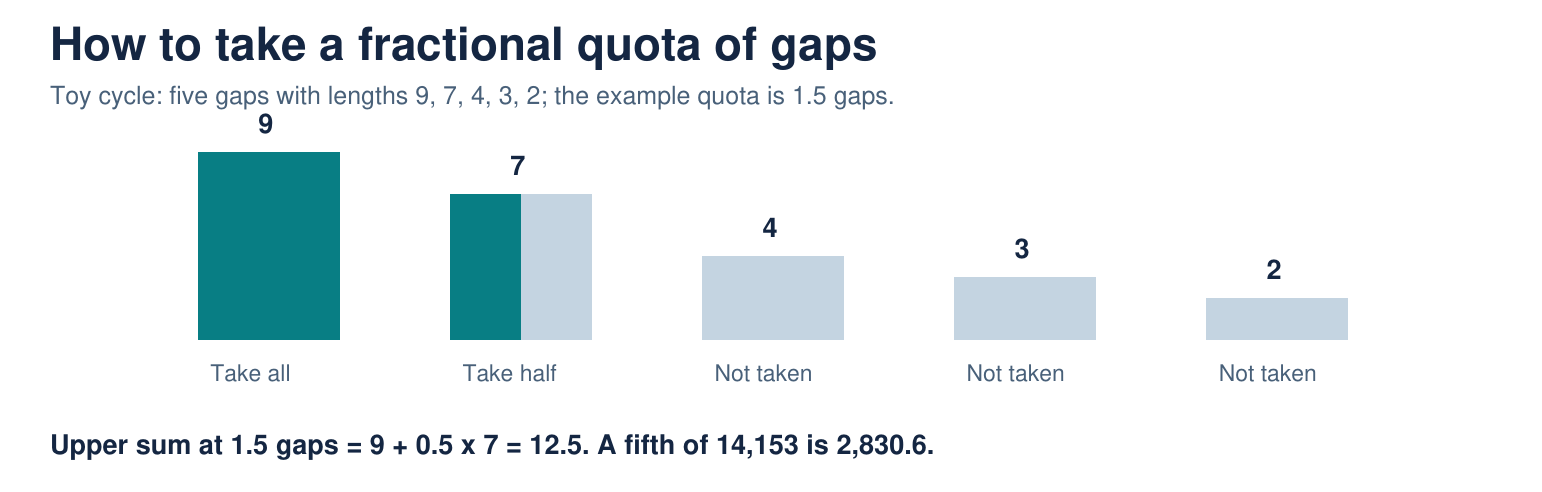}
\caption{Illustration of a fractional quota: a fraction of the next-largest gap is added after taking the full gaps. The illustrated values are a toy example \cite{boundaries}.}
\label{fig:quota}
\end{figure}

For sorted gaps $g_{(1)}\ge\cdots\ge g_{(N)}$, let
\[
 T_q(g)=\sum_{i=1}^{\lfloor q\rfloor}g_{(i)}
 +(q-\lfloor q\rfloor)g_{(\lfloor q\rfloor+1)},\qquad 0\le q<N,
\]
with $T_N(g)=R$. We use the same definition for other lists, taking their full sum at full quota. For $0\le p\le1$ define
\[
 S_\pi(p)=T_{pN}(g)/R,\qquad E(p)=\min_\pi S_\pi(p).
\]
The Pareto question fixes $p=1/5$ in advance (Figure~\ref{fig:quota}). Fractional inclusion makes the functional
well-defined even when $N$ is not divisible by five. Here $N=14{,}153$,
$q=2830+3/5$, and the scaled integer objective is $J=5T_q$.

For any nonnegative gap list, the variational identity
\begin{equation}\label{eq:top}
 T_q(g)=\max\left\{\sum_i y_i g_i:0\le y_i\le1,\ \sum_i y_i=q\right\}
 =\min_{h\ge0}\left[qh+\sum_i(g_i-h)_+\right]
\end{equation}
holds. The maximum follows by moving weight from a smaller gap to a
larger one. The minimum follows by a cutoff between consecutive ordered
gaps, with ties allowed. Thus the equivalent loss form is
\begin{equation}\label{eq:loss}
 T_q(g)=\sum_i g_i-\max_{h\ge0}\left[\sum_i\min(g_i,h)-qh\right].
\end{equation}
For integer quotas this is a sum of largest values \cite{ot}.
The positive-part representation is also the finite upper-tail
formula underlying conditional value-at-risk \cite{ru}. For a list
of $n$ gaps, $H_g(h)=\sum_i(g_i-h)_+=\max_{0\le q\le n}(T_q(g)-qh)$.
This duality is the empirical instance of integrated quantile
conjugacy \cite[Theorem~3]{gb}.
\begin{theorem}[Previously reported finite result]\label{thm:exact}
For the four boards and encoding above, $N=14{,}153$ and
\[
 E(1/5)=\frac{1{,}926{,}620{,}454}{5\cdot479{,}001{,}600}
       =0.804431740520\ldots .
\]
\end{theorem}
\begin{figure}[!htbp]
\centering
\includegraphics[width=.95\linewidth]{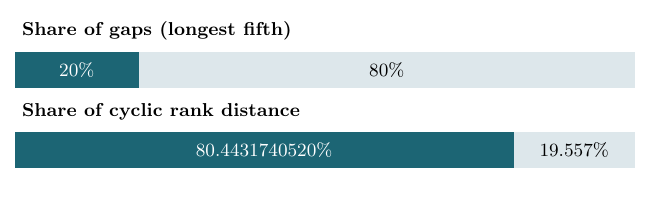}
\caption{The exact finite-corpus minimum at the fixed one-fifth quota.
The upper bar shows the fraction of gaps; the lower bar shows the
corresponding fraction of cyclic rank distance at a minimizing alphabet.
Teal indicates the same selected set of gaps in each bar (with fractional
inclusion at the cutoff). The separate structural certificate is a
lower bound, not an exact minimum.}
\label{fig:paretoshare}
\end{figure}
Figure~\ref{fig:paretoshare} compares the two shares at the minimum.
The current \emph{Evidence Companion}
\cite[Sections~3--5 and Appendices B--C]{boundaries} documents
this previously established value and its verification dependencies.
The independent X193 calculation in this paper certifies a lower bound;
it does not repeat the full all-order enumeration for the exact minimum. The moment calculation in
Section~\ref{sec:moments} provides context for the quota.
The endogenous balance point $E(p)=1-p$, near $p=0.19795326$ in
the public edition, answers a different question.

\begin{figure}[!htbp]
\centering
\includegraphics[width=.98\linewidth]{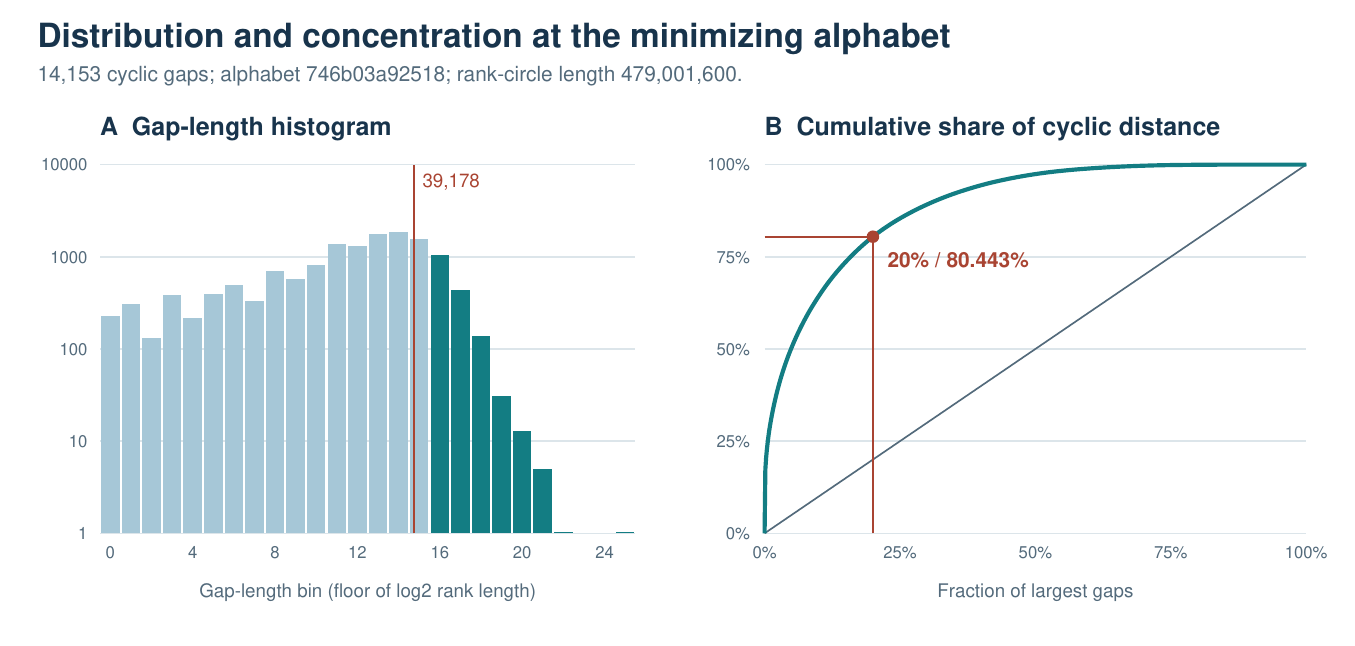}
\caption{Gap histogram (left, counts on a logarithmic scale) and cumulative concentration (right), computed from the archived verified words at the known minimizing order \texttt{746b03a92518}. The gray diagonal is the equal-gap reference. The curve is $S_\pi$, not the exact global envelope at every quota. The cutoff is 39,178 ranks; the marked point gives the exact one-fifth minimum.}
\label{fig:distribution}
\end{figure}

\begin{figure}[!htbp]
\centering
\includegraphics[width=.98\linewidth]{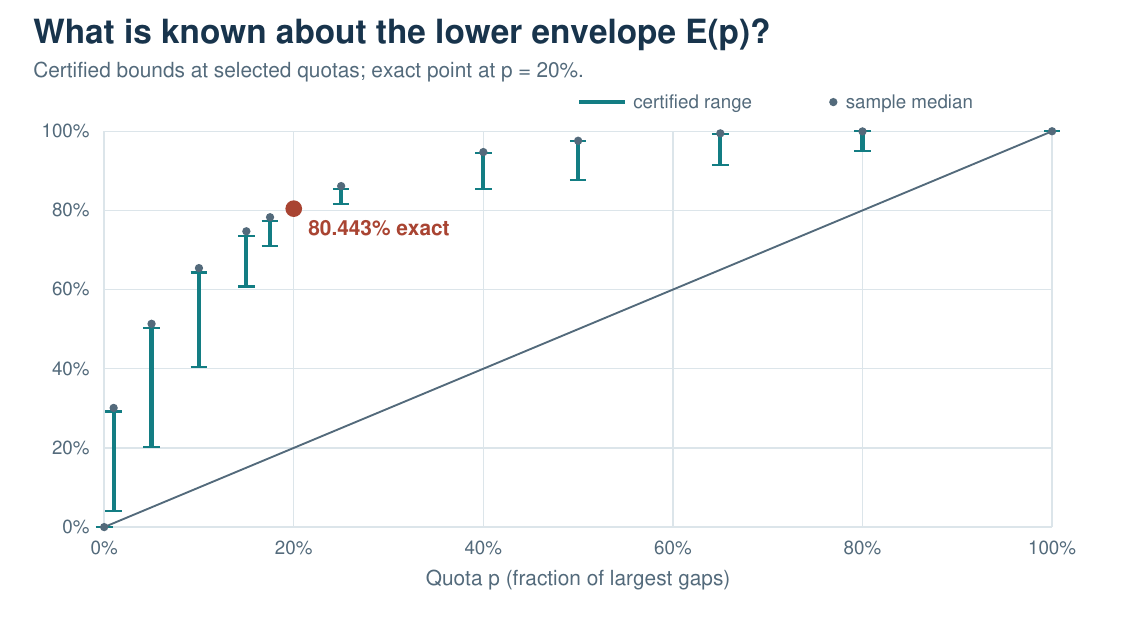}
\caption{Published pointwise bounds on $E(p)$ at selected quotas, rounded outward, and sample medians (gray dots); the marked one-fifth value is exact \cite[Section~3.1]{boundaries}. Outside the certified band, the intervals are bounds rather than exact envelope values. The diagonal is the equal-gap reference.}
\label{fig:envelopebounds}
\end{figure}
\begin{figure}[!htbp]
\centering
\includegraphics[width=.85\linewidth]{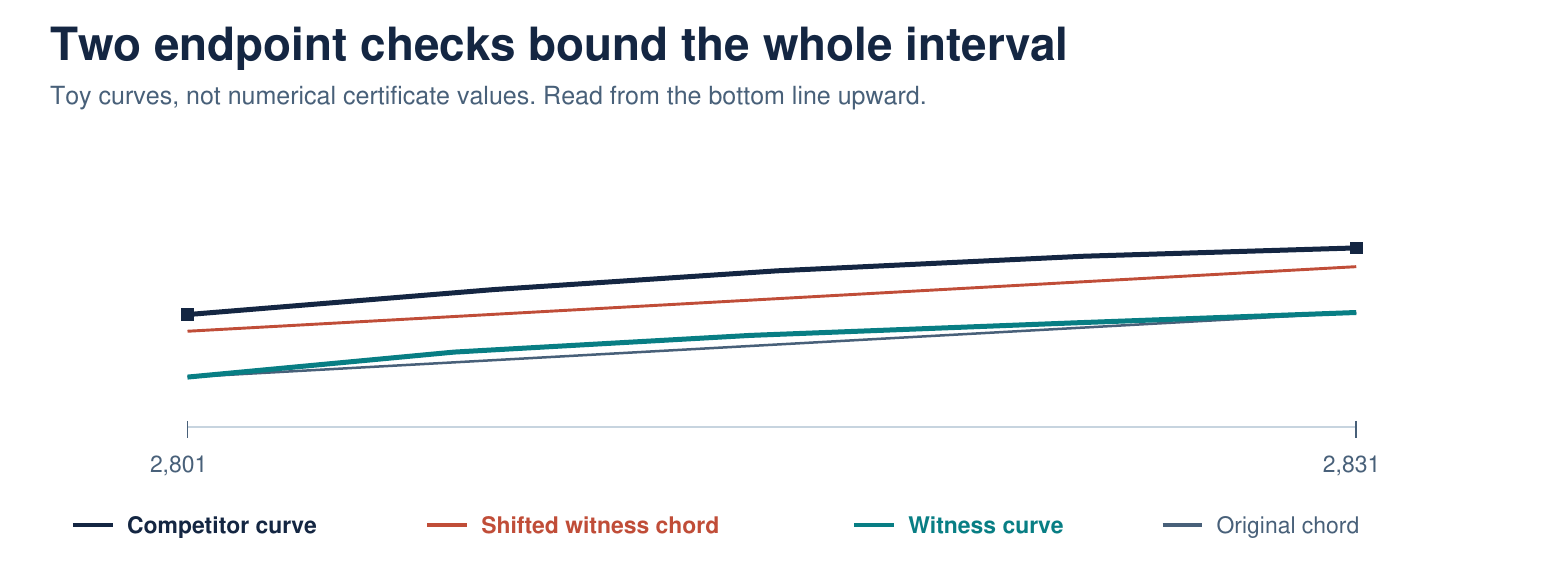}
\caption{Schematic of the previously reported exact lower-envelope verification in the certified quota band: concavity places a competitor above its chord. The new all-order structural bound does not require this earlier chord calculation \cite{boundaries}.}
\label{fig:endpointchord}
\end{figure}

The earlier exact-envelope verification in its certified quota band used the chord method illustrated in Figure~\ref{fig:endpointchord}.
\begin{example}[Cardinality alone cannot explain the observation]
Choose $N$ positions on a rank circle of size $R$ as evenly as possible.
The gap lengths are either $\lfloor R/N\rfloor$ or $\lceil R/N\rceil$.
Consequently $T_{N/5}/R$ differs from $1/5$ by at most $N/(5R)$.
The same support size and rank circumference can therefore give a
concentration close to $20\%$. A restriction on
where the codes occur is indispensable.
\end{example}

\section{Geometry produces a prefix mask}\label{sec:geometry}
A prefix of length $k$ fixes the first $k$ labels and therefore defines
an entire interval of
\[
 W_k=(12-k)!
\]
ranks in every chosen alphabet. Let $P_k$ be the set of length-$k$
prefixes of the code support. Geometry determines these sets. A
prefix can occur only if its partial placements extend to a tiling
with the specified order of anchors. Their lexicographic positions
depend on the chosen alphabet, but their membership does not.

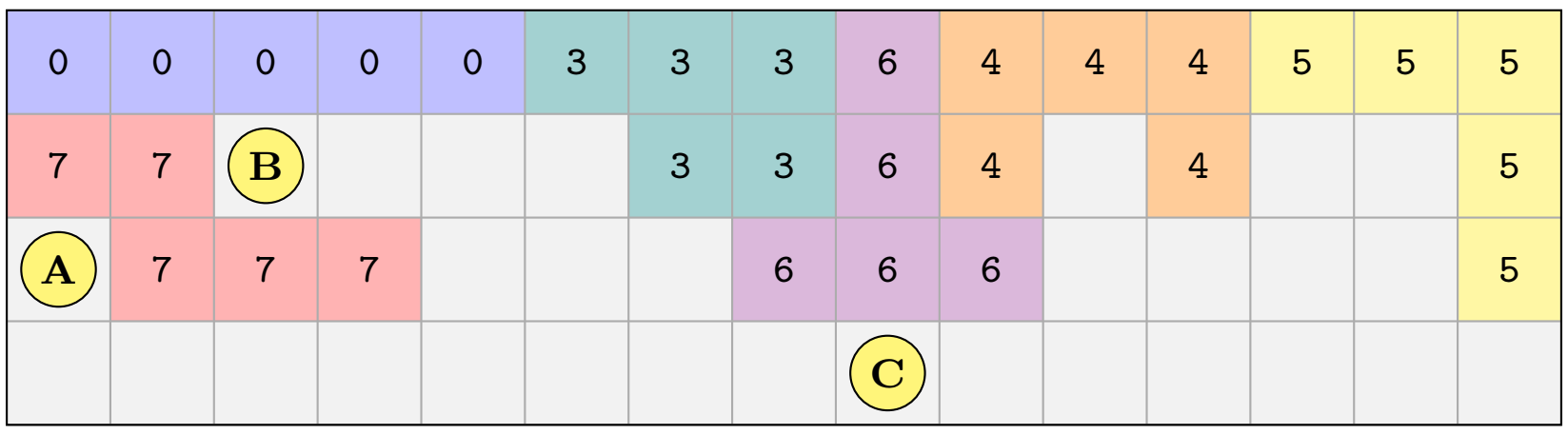
\begin{figure}[!htbp]
\centering
\begin{tikzpicture}[x=.72cm,y=.72cm]
\foreach \row [count=\r from 0] in {{0,0,0,0,0,3,3,3,6,4,4,4,5,5,5},
 {7,7,X,X,X,X,3,3,6,4,X,4,X,X,5},
 {X,7,7,7,X,X,X,6,6,6,X,X,X,X,5},
 {X,X,X,X,X,X,X,X,X,X,X,X,X,X,X}}{
 \foreach \v [count=\c from 0] in \row{
  \ifnum\pdfstrcmp{\v}{X}=0
    \fill[gray!10] (\c,-\r) rectangle ++(1,-1);
  \else
    \ifcase\numexpr\v\relax \def\col{blue!25}\or \def\col{gray!10}
     \or\def\col{gray!10}\or\def\col{teal!36}\or\def\col{orange!40}
     \or\def\col{yellow!45}\or\def\col{violet!28}\or\def\col{red!30}\fi
    \fill[\col] (\c,-\r) rectangle ++(1,-1);
    \node at (\c+.5,-\r-.5) {\scriptsize\ttfamily \v};
  \fi
 }
}
\foreach \c in {0,...,15}{\draw[gray!65,thin] (\c,-4)--(\c,0);}
\foreach \r in {0,...,4}{\draw[gray!65,thin] (0,-\r)--(15,-\r);}
\draw[black] (0,-4) rectangle (15,0);
\foreach \x/\y/\m in {.5/-2.5/A,2.5/-1.5/B,8.5/-3.5/C}{
 \filldraw[fill=yellow!65,draw=black] (\x,\y) circle (.36);
 \node at (\x,\y) {\scriptsize\bfseries \m};
}
\end{tikzpicture}
\caption{A partial placement with the numerical code \texttt{036457} on a $4\times15$ board. This is a verified example from the current Reader \cite[Section~13]{boundaries}: six pieces can be placed in the required first-appearance order. Only piece 1 can cover A; only pieces 1 and 2 can cover B or C, and no placement covers two marked cells. Thus a completion is impossible.}
\label{fig:geometric_obstruction}
\end{figure}
\subsection{Obtaining the masks}
A partial-placement search chooses the earliest free cell and tries
placements of the required next piece that cover this cell. This
anchor rule is necessary because all earlier cells have already been covered,
and any next piece must contain the earliest free cell. Conversely,
a sequence satisfying this rule and covering the board determines the
prescribed first-appearance order. Consequently exhaustive
first-cell branching is an exact-cover search, as in the general
methodology of \cite{knuth}.
\paragraph{Exclusion and existence.}
For each board and prefix retain every possible residual region with
its remaining types. An exclusion must cover every such state on all
four boards. Associate to each available placement a binary column
marking its cells and its type. A completion sums to the all-ones
target. Over $\mathbb F_2$, an odd collection of requirements meeting
every column evenly rules out a completion.

Conditioning on a placement or on two compatible placements subtracts
their columns from the target. The other columns must be compatible
with each conditioned placement. Failure of the residual span test
therefore excludes the placement or the pair. In a synchronous round
each test uses the previously certified compatibility graph. Induction
preserves every completion. A geometric exclusion by this method
requires coverage of all alternative residual regions, boards and
placement rows. One positive completion is sufficient for existence.

A short example illustrates this distinction.
After eight letters, place the next two types in first-cell order.
The last two types fit precisely when one has a placement whose
complement in the ten remaining cells is a placement of the other.
The first remaining cell fixes their order. Take the union over all
states and boards before counting. The resulting order flags contain
completion information. Section~\ref{sec:results} takes the count
as given and tests inclusion separately.

\subsection{What a mask guarantees on the rank circle}
For a fixed alphabet, list the occupied prefix addresses in cyclic
order, and let $D_i$ be the distance between the starts of the
$i$th and next occupied blocks in units of blocks. Thus
$D_i\ge1$. If the leftmost occupied offset in block $i$ is $L_i$ and
the distance from its rightmost occupied offset to the last rank of
the block is $R_i$, the external gap across the seam is exactly
\begin{equation}\label{eq:seam}
 g_i^{\rm ext}=(D_i-1)W+1+R_i+L_{i+1}.
\end{equation}
The term $(D_i-1)W+1$ accounts for the empty blocks and the unit step between consecutive blocks. Write $b_i=(D_i-1)W+1$. Because the end offsets are
nonnegative, the external gaps are at least $b_i$. The remaining gaps
lie inside occupied blocks. Selecting only some of the external gaps,
and assigning zero weight to the internal gaps, is legitimate in
\eqref{eq:top} whenever the total external quota is feasible.

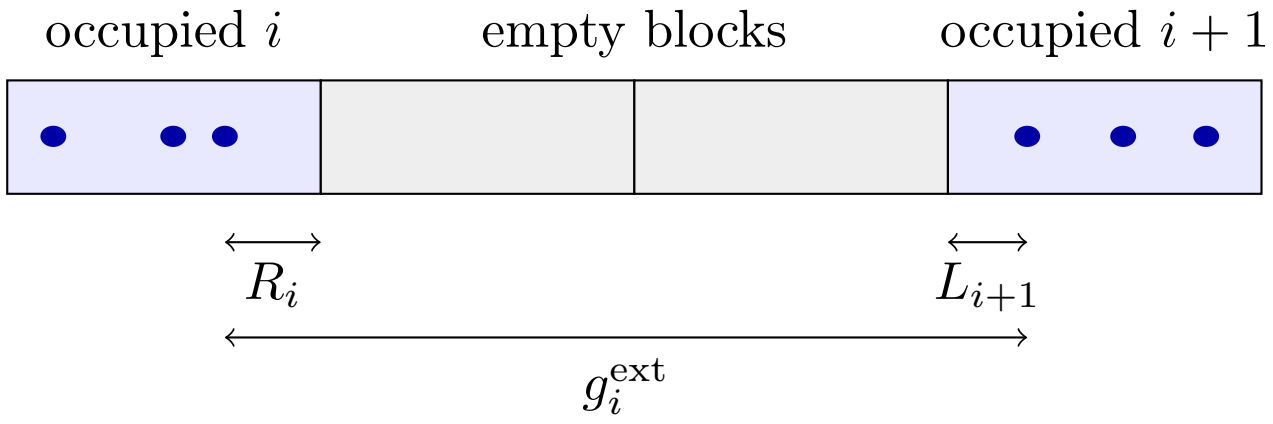
\begin{figure}[!htbp]
\centering
\begin{tikzpicture}[x=1.22cm,y=1cm,font=\small]
\draw[fill=blue!9] (0,0) rectangle (1.7,.75);
\draw[fill=gray!13] (1.7,0) rectangle (3.4,.75);
\draw[fill=gray!13] (3.4,0) rectangle (5.1,.75);
\draw[fill=blue!9] (5.1,0) rectangle (6.8,.75);
\foreach \x in {.25,.9,1.18,5.53,6.05,6.5}{\fill[blue!65!black] (\x,.38) circle (.07);}
\node at (.85,1.06){occupied $i$};
\node at (3.4,1.06){empty blocks};
\node at (5.95,1.06){occupied $i+1$};
\draw[<->] (1.18,-.32)--(1.7,-.32) node[midway,below]{$R_i$};
\draw[<->] (5.1,-.32)--(5.53,-.32) node[midway,below]{$L_{i+1}$};
\draw[<->] (1.18,-.95)--(5.53,-.95) node[midway,below]{$g_i^{\rm ext}$};
\end{tikzpicture}
\caption{The geometry-to-rank seam. Empty prefix intervals give a guaranteed
length. Unknown endpoint offsets contribute nonnegative additional length.
The drawing is schematic.}
\label{fig:seam}
\end{figure}

\paragraph{A worked seam.}
At depth eight $W=24$. Suppose that two whole blocks are empty
between successive occupied blocks, the last marked offset in the
first is 19 and the first marked offset in the next is 6.
Then $D_i=3$, $R_i=4$, $L_{i+1}=6$, and the gap is
\[
  3\cdot24+6-19=59
  =\underbrace{2\cdot24+1}_{\text{known from occupancy}}+
   \underbrace{4+6}_{\text{two different margins}}.
\]
If the next block has just that one mark, it also supplies 17
unused ranks on its other side. The two margins sum to 23 whatever
its offset. A quota that selects both adjacent gaps can use all 23
without knowing the position of the mark. A quota selecting only
one of them needs information about the direction of the margin.
This distinction motivates the two terms in the next theorem.
\section{A weighted-seam theorem}
\begin{theorem}[Directional and joint endpoint certificate]\label{thm:weights}
Consider a finite nonempty support of integer ranks on a circle
partitioned into equal blocks of width $W$. Suppose its occupied
blocks are known. For each occupied block assume certified nonnegative
integers $\ell_i,\rho_i,c_i$ such that
$L_i\ge\ell_i$, $R_i\ge\rho_i$ and $L_i+R_i\ge c_i$.
Define
\[
 b'_i=b_i+\rho_i+\ell_{i+1},\qquad
 c'_i=(c_i-\ell_i-\rho_i)_+ .
\]
For every $0\le y_i\le1$ with $\sum_i y_i=q$,
\begin{equation}\label{eq:weighted}
 T_q(g)\ge F(y):=\sum_i b'_i y_i+
                    \sum_i c'_i\min(y_{i-1},y_i).
\end{equation}
All indices in this statement are cyclic.
\end{theorem}
\begin{proof}
Extend the vector of external-seam weights by zeros on the internal
gaps. By \eqref{eq:top} and \eqref{eq:seam}, the objective obtained by
this selection is
$\sum b_i y_i+\sum (L_i y_{i-1}+R_i y_i)$.
Write $L_i=\ell_i+u_i$, $R_i=\rho_i+v_i$,
where $u_i,v_i\ge0$ and $u_i+v_i\ge c'_i$. Hence
$u_i y_{i-1}+v_i y_i\ge c'_i\min(y_{i-1},y_i)$.
Summing proves the inequality. It remains valid if two neighbouring
blocks share a seam, since the two endpoint fields of that seam are
distinct terms in \eqref{eq:seam}.
\end{proof}
The theorem's value is that it is independent of the positions being
hidden. For a known one-point block, $L_i+R_i=W-1$ exactly.
Thus the entire unused width contributes when both incident seams
are fully selected. This contribution cannot be obtained by lower
bounding the two fields independently by zero. For a block containing
several points, a bound on both fields or their sum can instead be
obtained from a necessary ordering constraint. Both kinds of
information can be combined using the residual joint slack $c'_i$.
\subsection{A first-cell directional certificate}\label{sec:fc}
For an occupied depth-$k$ block put $m=12-k\ge1$, $W=m!$ and
$s=(m-1)!$. Residual letter $j$ (numbered from zero) occupies
$[js,(j+1)s-1]$. Let $a,b$ be the minimum and maximum indices
in a sound superset of possible next letters over all retained states.
Every occupied block satisfies
\begin{equation}\label{eq:field}
 L_i\ge sa,\qquad R_i\ge s(m-1-b).
\end{equation}
If the block contains just one word, we also have $L_i+R_i=W-1$.
For such a singleton with incoming and outgoing weights $u,v\ge0$,
\begin{equation}\label{eq:firstcell}
 uL_i+vR_i\ge(W-1)\min(u,v)
 +s\big[(u-v)_+a+(v-u)_+(m-1-b)\big].
\end{equation}
Indeed, a singleton has unknown offset $z=L_i$ in
$[sa,(b+1)s-1]$, and the weighted expression is affine in~$z$.
Its minimum uses the left endpoint for $u\ge v$ and the right
endpoint otherwise. The permissible next labels can be computed
without determining the remaining suffix. If one residual state
has no placement covering its first free cell, it is impossible
and contributes no possible next letter. Taking the union over
all other retained states preserves necessity even if some of them
later prove impossible.

For depth six, $W=720$ and $s=120$.
For example, an incoming weight of 5, an outgoing weight of zero,
and a forced first type with residual index 5 give at least
$5\cdot120\cdot5=3000$ extra units in $J$.
No distinction between its remaining five suffix letters is required.
At depth eight a forced index of 3 with the same weights gives
$5\cdot6\cdot3=90$ units. The directional gain requires unequal
weights and a positive bound on the more heavily weighted side. If the weights are equal, the singleton's total unused
width was already credited and there is no additional directional
credit.
\subsection{Partial orders for multiple-point blocks}\label{sec:poset}
When two remaining types have placements in a residual state, compare
their anchors. If every possible completion satisfies that one type
precedes the other, that relation is a necessary comparison.
On a feasible state their transitive closure is a partial order.
Every actual suffix is a linear extension of that order.
For a fixed residual alphabet the lexicographically smallest
extension is constructed by repeatedly choosing the earliest
available minimal element. Every choice leaves an acyclic remaining
order. The analogous greedy choice of the latest available minimal
element gives the greatest extension. An induction on the number of
remaining labels proves the two claims.

For each state one may bound the smallest and greatest feasible
suffix ranks by the extremes of its linear extensions. Taking the
minimum lower endpoint and maximum upper endpoint over all relevant
states gives sound fields for their union, even when the union is
not represented exactly by a single partial order. This approach
does not assert that every linear extension is a geometric
completion. It is an explicit relaxation. In particular, separate
state orders can give stronger fields than the common comparisons
alone. The proof of \eqref{eq:weighted} does not require the extreme
orders to be realizable.
\section{When does occupancy determine a sharp bound?}\label{sec:sharp}
The question is whether all large gaps can be shortened to their
individual lower bounds at once. In this section $D_i$ is measured in
ranks and $L_i$ denotes a lower bound on a gap. Consider $m\ge1$ disjoint
occupied blocks in cyclic order with integer offsets $0,\ldots,B_i$.
The forward distance between starts is $D_i\ge B_i+1$, with a full
turn for $m=1$. Place $N$ distinct points freely, at least one per
block and none elsewhere. If $a_i,z_i$ are the extreme offsets, then
\[
 L_i=D_i-B_i,\qquad
 G_i=D_i+a_{i+1}-z_i=L_i+(B_i-z_i)+a_{i+1}.
\]
Write $g$ for \emph{all} cyclic gaps, including those inside blocks.
Fix $0<q\le m$ and $m\le N\le\sum_i(B_i+1)$. Let $h$ be the
$\lceil q\rceil$-th largest entry of $L$, so $h\ge1$. Cut the
cycle at the edges $S=\{i:L_i\ge h\}$. The resulting paths partition
the blocks, with isolated vertices allowed.

\begin{theorem}[Attainment with a fixed point budget]\label{thm:sharp}
On each path $P$, number its blocks $1,\ldots,n$ in forward order.
Start with $(t_1,x_1)=(0,0)$. For $1\le i<n$ set
\begin{align*}
 k_i&=\left\lceil (D_i-h-x_i)_+/h\right\rceil,
 &y_i&=\min(B_i,x_i+hk_i),\\
 t_{i+1}&=t_i+k_i,
 &x_{i+1}&=\min(B_{i+1},y_i+h-D_i).
\end{align*}
Define $\tau_P=t_n+\lceil(B_n-x_n)/h\rceil$. Then
\[
 \boxed{\displaystyle \min T_q(g)=T_q(L)
       \quad\Longleftrightarrow\quad \sum_P\tau_P\le N-m.}
\]
After finding $h$, the test takes $O(m)$ time and constant working
space for a cyclic scan.
\end{theorem}
\begin{proof}
The external gaps dominate $L$ coordinatewise. Equality requires
$G_i=L_i$ on $S$ and all other gaps at most $h$. Indeed, every edge
at the cutoff can receive positive weight in an optimal selection
for $L$. A new gap above $h$ can take weight from a cutoff edge,
since fewer than $q$ entries strictly exceed $h$. Conversely these
conditions preserve the upper sum, including any fractional last
weight. Each cut forces $z_i=B_i$ and $a_{i+1}=0$, so a path starts
at $a_1=0$ and ends at $z_n=B_n$.

An integer span $z-a$ needs exactly $\lceil(z-a)/h\rceil$ extra
points beyond its first point to keep consecutive gaps at most $h$.
Take steps of length $h$ and a shorter final step if necessary.
The budget counts extra points beyond one mandatory point per block.
For the first $i$ blocks let $Z_i(t)$ be the largest reachable last
offset using \emph{at most} $t$ extras, before imposing the final
right endpoint. We claim that
\[
 Z_i(t)=
 \begin{cases}
 -\infty & t<t_i,\\
 \min(B_i,x_i+h(t-t_i)) & t\ge t_i .
 \end{cases}
\]
This holds at $i=1$. To enter block $i+1$ after spending at most $u$
extras, one needs $Z_i(u)+h-D_i\ge0$. The earliest feasible budget
is $u=t_i+k_i$, since $D_i-h<B_i$ inside a path. For fixed $t\ge u$
the largest new last offset is
\[
 \min\{B_{i+1}, Z_i(u)+h-D_i+h(t-u)\}.
\]
The first offset can be chosen as far right as the incoming gap and
the block allow. By the induction hypothesis $Z_i(u)-hu$ is
nonincreasing on its feasible domain. The earliest budget therefore
maximizes the display, proving the recurrence.

Reaching $B_n$ costs exactly $\tau_P$ extras. The paths have disjoint
vertices, even if a single cut opens the entire cycle. Sum their costs.
Any unused budget can be filled at vacant offsets, since inserting
points only splits gaps at the fixed quota. The lower bound persists.
\end{proof}

\paragraph{External gaps and interval obstructions.}
If only $G$ is tested, a block with two points can use both extremes.
Give each uncut edge capacity $c_i=h-L_i$ and each cut capacity zero.
A singleton at $x$ sends $x$ units to its left edge and $B_i-x$ to
its right. For a path interval $I$ let $\Gamma(I)$ include all
incident uncut edges, including those leaving $I$. Set
\[
 \delta(I)=\left(\sum_{j\in I}B_j-\sum_{i\in\Gamma(I)}c_i\right)_+ .
\]
Blocks with extra points must meet every interval of
positive deficit. Conversely, once these blocks have zero demand,
the remaining singleton demands admit an integral assignment by
Hall's theorem or integral flow \cite{hall,flow}. Indeed, every
subset of singletons splits into consecutive intervals with disjoint
incident edge sets. The interval tests are precisely the capacity
inequalities. Choosing the right endpoint of the first uncovered
positive interval in order of finish is optimal, since the intervals
forcing successive choices are disjoint. Such an endpoint has
$B_i>0$, as deleting an endpoint with $B_i=0$ cannot reduce the deficit.

Write $\tau$ for this minimum number of choices. Thus $N-m\ge\tau$
characterizes external equality. When $h\ge\max_i B_i$ it also
characterizes full equality. For smaller cutoffs
Theorem~\ref{thm:sharp} accounts for points needed inside wide blocks.

For a disjoint family $\mathcal F$ of positive intervals, sum its
deficits after dropping up to $N-m$ largest terms. Let $W^*$ be the
maximum such sum. Put $r=q-\#\{i:L_i>h\}$ and
\[
 U=\#\{i:L_i=h\}+\#\{i:L_i<h,\ D_i+B_{i+1}>h\},
 \qquad\text{so that}\quad T_q(G)\ge T_q(L)+(r/U)W^*.
\]
At most $N-m$ intervals contain a block with extra points. The
remaining intervals require at least their combined deficit in excess
edge load. A shared edge is charged once
by taking the union, which can only decrease the total capacity
counted. Give unit weight to $L_i>h$ and distribute $r$ uniformly
over $L_i=h$ and those $L_i<h$ with $G_i>h$. Each excess unit then
earns at least $r/U$. In particular $W^*>0$ exactly when $\tau>N-m$.
This correction need not equal the full excess.
\section{Optimizing the weighted certificate}
We return to the equal-width notation of \eqref{eq:seam}, with
$D_i$ measured in blocks and $L_i$ the left margin.
The right side of \eqref{eq:weighted} is concave and piecewise
linear. It can be maximized via a linear program by writing
$z_i\le y_{i-1},y_i$, $z_i\ge0$ and maximizing
$\sum b'_iy_i+\sum c'_iz_i$ under the quota constraint.
An exact primal and dual pair verifies the optimum. For cycles,
there is also an efficient direct method.

For a binary selection $X$ of seams define
\[
 f(X)=\sum_{i\in X} b'_i+\sum_{i:\{i-1,i\}\subseteq X}c'_i,
 \qquad \phi(k)=\max_{|X|=k} f(X).
\]
Let $\widehat\phi$ denote the upper concave envelope of the discrete
graph of $\phi$.

\begin{proposition}[Concave envelope]\label{prop:envelope}
For $0\le q\le n$, where $n$ is the number of external seams,
$\max\{F(y):0\le y\le1,\ \sum_i y_i=q\}=\widehat\phi(q)$.
\end{proposition}
\begin{proof}
For $t\in(0,1]$ set $X_t=\{i:y_i\ge t\}$. Then
$F(y)=\int_0^1 f(X_t)\,dt$ because the integral of the joint
indicator is $\min(y_{i-1},y_i)$. Also $\int_0^1 |X_t|\,dt=q$.
Since $f(X_t)\le \widehat\phi(|X_t|)$ and $\widehat\phi$
is concave, Jensen's inequality gives $F(y)\le\widehat\phi(q)$.
For the reverse inequality, take two cardinalities on the upper
concave envelope bracketing $q$, with optimal binary choices
$X_-,X_+$. A convex combination of their indicators has the
specified total weight, and concavity of $F$ gives at least the
corresponding chord value. This equals $\widehat\phi(q)$.
\end{proof}

For any rational price $\lambda$ define the Lagrangian value
\[
 g(\lambda)=\max_X\bigl[f(X)-\lambda |X|\bigr].
\]
Then $\min_\lambda[g(\lambda)+\lambda q]=\widehat\phi(q)$.
The binary objective consists of a vertex term and nearest-neighbour
interaction on a cycle. To compute it, condition on the first binary
decision, traverse the remaining decisions, and close the cycle at
the last step. The dynamic-programming state holds the previous
decision and a best value. Ties can be resolved twice to obtain
minimum and maximum cardinalities among maximizers.

Starting with two cardinality-value points on the envelope bracketing
$q$, set $\lambda$ to the slope of their chord and solve the cycle
problem. If the optimizing points support a chord containing $q$,
the exact optimum is certified. Otherwise replace an endpoint with
a new hull point and continue. All operations can be done with
integers after clearing the denominator in $\lambda$. A feasible
weight vector together with an equal Lagrangian bound suffices to
certify the optimum, regardless of the search history.

\begin{example}[One fractional coordinate is not sufficient]
Take four seam variables on a cycle with all $b'_i=b$, all $c'_i=c>0$,
and quota $q=2$. A binary selection can earn at most $2b+c$.
The constant selection $y_i=1/2$ earns $2b+2c$.
At the corresponding price $b+c$, the two binary maximizers are
the empty and full sets. The optimum on the quota hyperplane is
therefore fractional across all four coordinates, not merely one.
Rounding a continuous optimal certificate may lose provable length.
\end{example}

For the singleton-only model, the independent continuous endpoint
relaxation is sharp. Each unknown offset varies over $[0,W-1]$,
and the seam objective is bilinear in offsets and weights. The
convex compact minimax theorem \cite{sion} permits interchanging
minimization and maximization. This gives \eqref{eq:weighted} as the
exact relaxed minimax value when non-singleton blocks are allowed
both endpoints. Integer ranks or additional constraints may invalidate
attainability of the relaxed optimum. A discrete attaining witness,
where one is claimed, must be checked with its internal gaps as well.
For instance, with three contiguous blocks of width two and
occupancies $1,2,2$, the external continuous minimum for quota one
is $3/2$. The singleton has either integer offset zero or one, so
the discrete minimum is 2. Such artificial rank witnesses are
information-model examples and are not necessarily realizable by
tilings.
\section{A compact all-alphabet geometric certificate}\label{sec:group}
The preceding inequalities are for a known alphabet. The extremal
problem requires control of every alphabet.
We first group the orders by fixed outer letters and then exploit
the common order of occupied blocks.

\subsection{Grouping and exact coverage}
Reverse the alphabet without reversing a word. Its Lehmer digits are
complemented, giving
$r_{\pi^{\rm rev}}(w)=R-1-r_\pi(w)$.
The cyclic gap multiset is invariant under this reflection. Hence
every pair of reflected alphabets can be represented by the order
whose first label precedes its last label in a fixed bookkeeping
order. Fix the ordered first four and ordered last four labels,
leaving the four middle labels free. This yields
\[
 \frac{12!}{2\cdot4!}=9{,}979{,}200
\]
classes of fixed ordered ends modulo reversal. Each represents 48
orders, the 24 middle permutations and their reversals.
A class certificate must bound all 24 represented orders. It is
not enough to evaluate the canonical arrangement of the middle four.

For an occupancy mask, the base external gap lengths $b_i$ induce
a piecewise-linear loss function \eqref{eq:loss}. Factorial prefix
intervals allow the gap histogram and clipped-distance sums to be
bounded by joining intervals. The group construction uses upper
bounds on the loss terms and on their slopes, rather than taking
the maximum of independent minima. In particular, the sum of
upper bounds for disjoint sectors dominates the corresponding
total under the common alphabet. This avoids the invalid inference
that local alphabet optima are mutually compatible.

Classes that the group estimate leaves open require direct checks.
A lower bound for the whole family is the least of the bounds on
the disjoint branches. Attainment requires a separate witness.

For clarity, the clipped-distance computation can be stated explicitly.
Let $M=R/W=\sum_iD_i$. Applying \eqref{eq:loss} to the base step
vector gives an exact integer formula for the base certificate:
\begin{equation}\label{eq:baseinteger}
 J_{\mathrm{base}}=
 W\left[5M-\max_{v\in\mathbb{Z}_{\ge0}}
 \left\{5\sum_i\min(D_i,v)-Nv\right\}\right]-N(W-1).
\end{equation}
Indeed $T_q(b)=WT_q(D)-(W-1)q$, and the integer entries of $D$
make the threshold optimization attain its minimum at an integer
cutoff. The use of $M$ here, rather than a count of occupied
blocks, includes the closing distance exactly.

In a first-letter sector replace the contribution of distances
internal to each occupied four-letter interval by the full span
between its first and last occupied fine blocks. Keep
$\min(D,v)$ for the steps between consecutive occupied four-letter
intervals of that sector. Their sum plus the spans defines a concave
upper function $f(v)$ for the sector's capped-distance sum.
Its right derivative counts the retained steps strictly larger
than $v$. The eleven cyclic intersector steps contribute at most
$11v$. For a canonical class, remove the sector label before
projecting its order. If that label was in a fixed outer position,
try each eligible replacement from the free middle set. Otherwise
the projected outer positions are known. All six arrangements of
the three projected middle labels are included, with simultaneous
reversal when necessary. This includes every actual projection.

At each anchor $t$ sum over sectors the maximum $X_t$ of the
sector values, and separately the minimum and maximum right slopes
$l_t,u_t$ over included projections. For every order in the class,
an upper bound for the sum of sector functions is
\[
 B(v)=\min_t\{X_t+(v-t)
   (l_t\,\mathbf{1}_{v<t}+u_t\,\mathbf{1}_{v\ge t})\}.
\]
This follows from the supporting-line inequality for a concave
function, and the sign of the displacement determines which slope
bound is safe. It is legitimate that the local maximizers need not
coincide. For the six-letter envelope use anchors $(50,53,56)$
and let $C=56$ denote the last anchor.
The class is eligible for closure when $5u_C\le N-55$.
For $v\ge C$ the last line then gives a nonincreasing upper
bound on $5B(v)-(N-55)v$. Thus only integer thresholds through
$C$ and the tail endpoint need be considered in
\eqref{eq:baseinteger}. Classes failing the tail test or the
screening lower bound are retained for direct scoring. The same
slope condition independently supplies the long-seam count used
in the following subsection.

\subsection{Projected empty neighbours}
Let $C=40320/W$ be the width in fine blocks of a length-four
prefix interval, where $40320=8!$.
Suppose a closed-class certificate bounds the number of
within-sector block steps $D_i>C$ by 2819. There are eleven
nonempty first-letter sectors in the present geometry, so at most
eleven additional cyclic transitions are possible. Hence at most
2830 external steps have $D_i>C$. Every such base seam can receive
full weight in the selection of the largest $2830+3/5$ base gaps.
This conclusion concerns the base-gap selection, not the unknown
ordering of actual endpoint-corrected gaps. The fixed selection
is already feasible for \eqref{eq:weighted}.

Call $Gx$ a \emph{centre} if $G$ is a three-letter prefix and its
child $Gx$ contains exactly one distinct full code. Delete the three labels in $G$ from the alphabet. If the immediate
left and right neighbours $a,b$ of $x$ exist in the resulting
linear order and $Ga,Gb$ are empty, both external steps adjacent
to the single occupied fine block exceed $C$.
Each such centre contributes $W-1$ to $T_q$
whenever these two seams receive full weight.

\begin{lemma}[Projected neighbours]\label{lem:project}
For a centre $Gx$, seek a consecutive window of the full alphabet
with endpoints $a,b$, containing $x$ between them, with all other
interior symbols in $G$. Require $a,b\notin G$ and $Ga,Gb$ empty.
Counting these windows with their centre multiplicities counts
exactly the centres flanked by two empty children after deletion.
\end{lemma}
\begin{proof}
Deletion leaves the consecutive triple $axb$. Conversely the two
projected neighbours determine the endpoints uniquely. At most
three deleted symbols occur inside, so lengths three through six
suffice. No window crosses the end of the linear alphabet.
\end{proof}
Let $S$ be the set of labels already placed and $v$ the ordered suffix
of at most five. On appending $y\notin S$, charge the sum $c(vy)$ of
matches ending at $y$ over those four lengths. The recurrence is
\[
 d(S\cup\{y\},\operatorname{last}_5(vy))
 \gets \min\{d(S\cup\{y\},\operatorname{last}_5(vy)),\,d(S,v)+c(vy)\}.
\]
Start at zero for the empty word and infinity elsewhere. The state
retains every symbol needed by future windows. This refinement
is optional and plays no role in Theorem~\ref{thm:boundary}.
A shared seam has a separate
margin at each end.

\subsection{Directed fields at depth six}
One empty neighbour already qualifies the adjacent external step.
For each occupied six-letter block $u$, union the types covering the
first free cell over surviving states to obtain $T(u)$. Even for
several words, the two separate inequalities in \eqref{eq:field}
hold with $s=120$ and the extreme residual indices of $T(u)$.

For an empty left neighbour $Ga$ of $Gx$, partition the letters
remaining after $Gx$ into three ordered groups, those before $a$,
$a$ itself and those after $a$. Retain the earliest occupied group
of fifth letters and, for each such choice, the earliest occupied
group of sixth letters. The actual leftmost child survives both tests.
For each retained $u$, count unused letters in groups strictly earlier
than the first group meeting $T(u)$. The minimum count over these
children times 120 is a valid left field $f_L$. Reverse the order for
$f_R$. A directed pair occupies at most five consecutive positions.

If both projected neighbours are visible in a window of length at most
five, splitting the far group at the opposite neighbour refines each
qualifying field to $f'\ge f$. Add only $f'-f$. For a sole word with
two empty neighbours in such a window, replace both refinements by
$719-f_L-f_R$. The two sides then contribute exactly 719. Distinct extreme children supply separate margins. If one child
supplies both ends but contains multiple words, use only its two
individual bounds. The same recurrence needs only
the last four labels and the used set, which determines the groups
outside each window. Charge each pair and refinement once,
when its last symbol appears.
These refinements require more information than the outer
bound proved below.

\section{What moments reveal about the word count}
\label{sec:moments}
The quota counts distinct words. Different partial placements may
lead to the same word, so counting paths would overstate the quota.

Fix a length-six prefix $u$. There are six remaining labels and
fifteen pairwise comparisons. For a suffix permutation $s$ form
the vector $v_s\in\{0,1\}^{16}$ whose first coordinate is 1
and whose other coordinates indicate the pair orderings.
If $m_s$ is a nonnegative integer multiplicity of successful
completions of $u$ with suffix $s$, set
\[
 G_u=\sum_s m_s v_sv_s^{\mathsf T}.
\]
A constrained completion dynamic program computes the entries.
The constant counts all successful completions. Linear and
quadratic comparison monomials count completions satisfying one
or two specified comparisons. State aggregation can combine
partial placements and boards. Repeated histories may affect
$m_s$, but not which $m_s$ are positive, provided all completions
are covered and no spurious completions are counted.

\begin{proposition}[Support constraints from moments]
Let $G=\sum_i m_i v_i v_i^{\mathsf T}$ with $m_i\ge0$. If
$m_i>0$, then $v_i\in\operatorname{col}(G)$.
\end{proposition}
\begin{proof}
For $z\in\ker G$, the identity
$0=z^{\mathsf T}Gz=\sum_i m_i(z^{\mathsf T}v_i)^2$
implies $z^{\mathsf T}v_i=0$ for every positive coefficient.
Hence each active vector lies in
$(\ker G)^\perp=\operatorname{col}(G)$ by symmetry of $G$.
\end{proof}

For each $u$ take the vectors in this space among the $720$ abstract
suffix permutations and solve for $m_s$. The support size counts
positive entries and adds over disjoint prefixes. Several feasible multiplicity vectors may have different
support sizes. The following example illustrates the ambiguity.

Suppose the eight candidates form a cube on three comparison bits
$X,Y,Z$ and all other pair indicators restrict to constants, bits or
their complements. Let the total mass be 8, each bit sum 4 and each
two-bit product sum 2. The two masses along each edge then sum
to 2, since fixing two bits specifies an edge. A mass $a$ at $000$
forces $2-a$ at each neighbour and the alternating pattern throughout.
Thus $a=0,2$ give support four and $a=1$ gives eight. A cubic count
$\sum_s m_s X_sY_sZ_s=1$ fixes the mass at $111$, forcing $a=1$.
The count used in Section~\ref{sec:results} can be checked directly
against the public geometric archive.

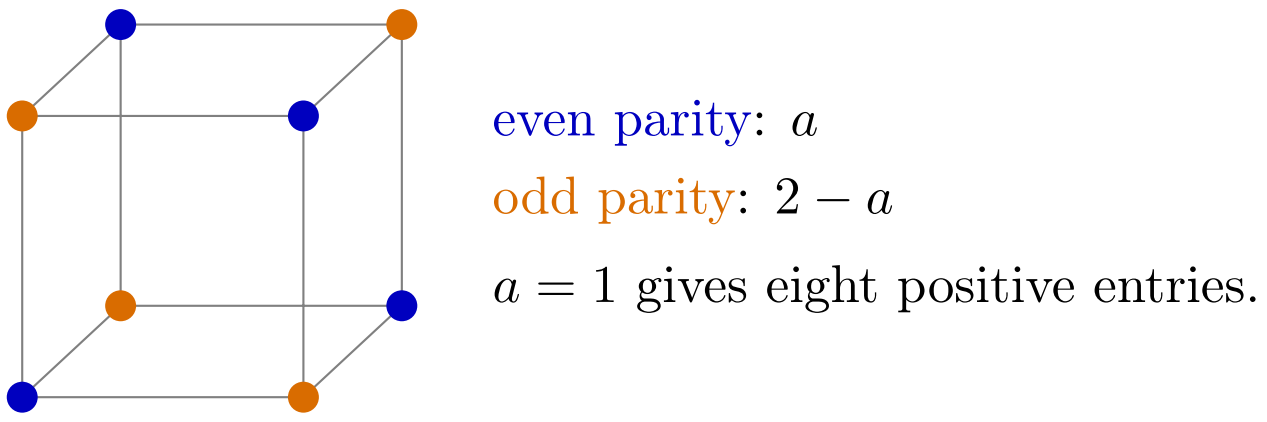
\begin{figure}[!htbp]
\centering
\begin{tikzpicture}[scale=.93,font=\small]
\coordinate (A) at (0,0); \coordinate (B) at (2,0);
\coordinate (C) at (0,2); \coordinate (D) at (2,2);
\coordinate (E) at (.7,.65); \coordinate (F) at (2.7,.65);
\coordinate (G) at (.7,2.65); \coordinate (H) at (2.7,2.65);
\draw[gray] (A)--(B)--(D)--(C)--(A) (E)--(F)--(H)--(G)--(E)
  (A)--(E) (B)--(F) (C)--(G) (D)--(H);
\foreach \p in {A,D,F,G}{\fill[blue!75!black] (\p) circle(.11);}
\foreach \p in {B,C,E,H}{\fill[orange!85!black] (\p) circle(.11);}
\node[right] at (3.2,1.95) {\textcolor{blue!75!black}{even parity}: $a$};
\node[right] at (3.2,1.4) {\textcolor{orange!85!black}{odd parity}: $2-a$};
\node[right] at (3.2,.77) {$a=1$ gives eight positive entries.};
\end{tikzpicture}
\caption{An abstract parity ambiguity in a quadratic moment system.
The additional cubic count distinguishes the alternating patterns.}
\label{fig:cube}
\end{figure}

\begin{figure}[!htbp]
\centering
\includegraphics[width=.98\linewidth]{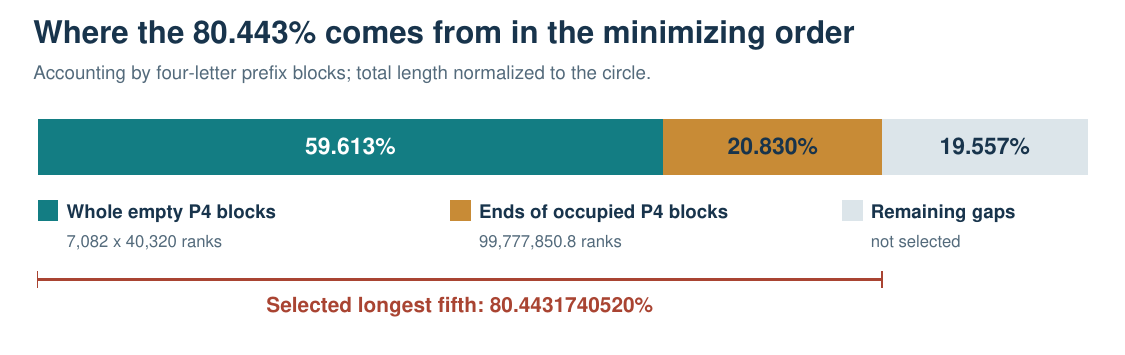}
\caption{Exact accounting at the known minimizing alphabet. The $7,082$ completely empty four-letter prefix blocks contribute $59.6128$ percentage points; empty ends of occupied blocks contribute $20.8304$ points. The remainder is outside the selected quota. This decomposition is documented in the current Reader \cite[Section~56]{boundaries}; it is not an independent derivation of the all-alphabet minimum.}
\label{fig:decomposition}
\end{figure}
\section{The Pareto threshold from four-letter boundaries}\label{sec:results}
Fix the two sets $C^*$ and $X_{193}\subset C^*$ specified in the
X193 verification materials \cite{boundaries}. Put
\[
 \mathcal A_X=C^*\setminus X_{193},\qquad
 |C^*|=12{,}166,\quad |X_{193}|=193,\quad |\mathcal A_X|=11{,}973.
\]
These are ordered six-letter prefixes. Membership is fixed before an
alphabet is applied. For each common alphabet $\pi$, rank the prefixes
among the $M=665{,}280$ possible six-letter prefixes. Each slot represents
720 consecutive ranks on the circle of size $R=12!$. Each four-letter
block contains 56 slots. In each of the 4,798 blocks meeting
$\mathcal A_X$, let $a_i,z_i$ denote its first and last remaining slot
indices in absolute, zero-based coordinates. Define the allowed set
\[
 I_\pi=\bigcup_i \bigl([720a_i,\,720(z_i+1)-1]\cap\mathbb Z\bigr).
\]
All intervening slots are allowed, including holes. A configuration
may leave entire blocks vacant.

\begin{theorem}[Fixed outer family, computational]\label{thm:boundary}
For every common alphabet $\pi$ and every set $P\subseteq I_\pi$
of $N=14{,}153$ distinct ranks, let $g(P)$ include the closing gap.
Then, at fixed $q=N/5$,
\[
 J(P)=5T_q(g(P))\ge 1{,}916{,}007{,}593=4R+1{,}193 .
\]
In particular $J(P)/(5R)$ is at least $80.0000498119\%$,
with the percentage truncated downwards.
\end{theorem}

\begin{proof}
Order the blocks cyclically and set
$S=\sum_i(z_i-a_i)$ and $D_i=a_{i+1}-z_i$, adding $M$ on closure.
Then $D_i>0$ and $\sum_i D_i+S=M$.
Place one auxiliary mark in each vacant slot of the envelope.
Splitting a gap cannot increase $T_q$ at fixed quota. In the
maximizing formulation of \eqref{eq:top}, give the original gap
the larger of the weights assigned to its two parts. Since $q\le N$, the original
list has capacity to absorb the unused quota.
After all insertions each of the 4,798 gaps across blocks has
length at least $1+720(D_i-1)$. Since $4{,}798>q$,
\[
 J(P)\ge N+720E_{\partial P_4},\qquad
 E_{\partial P_4}=5T_q((D_i-1)_i).
\]
For integer gaps the cutoff in \eqref{eq:loss} can be taken at an
observed gap $t$. Substitution of $v=t+1$ gives
\begin{equation}\label{eq:p4boundary}
 E_{\partial P_4}=5M-N-
 \max_{v\in\mathbb Z_{\ge1}}
 \left\{5\left(S+\sum_i\min(D_i,v)\right)-Nv\right\}.
\end{equation}
For $v\ge1$ each internal unit step contributes one.
Thus the span substitution of Section~\ref{sec:group} is exact for
this envelope before the sector bounds are applied.
The input has eleven nonempty first-letter sectors.
An independent implementation of Section~\ref{sec:group} computed the
following disjoint partition for this fixed family.
\begin{center}
\begin{tabular}{@{}lrr@{}}
\toprule
Branch & Classes & Least certified $E_{\partial P_4}$\\
\midrule
Grouped lower bounds & 9,949,844 & 2,661,102\\
Direct evaluations & 29,356 & 2,661,109\\
\bottomrule
\end{tabular}
\end{center}
For the grouped branch use anchors $50,53,56$. Bound the eleven
intersector steps, including closure, by $11v$. Retain the last
supporting line at 56 for the tail if $5u_{56}\le N-55$. Send the
other tail cases to direct evaluation. An additional trial at zero
only weakens the certified floor. The group screening threshold is
$2{,}661{,}101$. The least floor actually obtained was $2{,}661{,}102$,
as witnessed by class \texttt{037a456b9281}.

The direct branch includes all eleven tail exceptions. It checks
all $29{,}356\cdot24=704{,}544$ representative orders from the
same mask, without importing scores from earlier passes.
Its minimum occurs at \texttt{1ab592764038} with $t=53$.
Each key fixes the ordered first and last four letters.
Reversing the alphabet complements all ranks and preserves
cyclic gaps under reflection. The key and middle-order checks
described in Section~\ref{sec:xreplay} establish disjoint coverage of
\[
 48(9{,}949{,}844+29{,}356)=479{,}001{,}600
\]
alphabets with no violations. The smaller branch floor gives
$14{,}153+720\cdot2{,}661{,}102=1{,}916{,}007{,}593$.
\end{proof}

\begin{figure}[!htbp]
\centering
\begin{tikzpicture}[x=.695cm,y=.87cm,font=\small\sffamily]
\foreach \i in {0,...,17}{
 \fill[teal!14] (\i+.035,0) rectangle (\i+.965,.76);
}
\foreach \i in {0,3,4,6,10,12,13,17}{
 \fill[blue!65!black] (\i+.035,0) rectangle (\i+.965,.76);
}
\foreach \i in {1,5,7,9,11,14}{
 \node[teal] at (\i+.5,.38) {\textbf{+}};
}
\draw[blue!65!black,thick] (9,-.1)--(9,.92);
\node at (4.5,1.2) {One prefix};
\node at (13.5,1.2) {Next prefix};
\draw[thick,orange!85!black] (7,-.1)--(7,-.32)--(10,-.32)--(10,-.1);
\node[below] at (8.5,-.36) {One continuous empty stretch};
\end{tikzpicture}
\caption{Schematic example of local runs of empty four-letter blocks in two rows of nine. Adjacent runs across a row boundary merge into a single cyclic gap; the six local starts shown here give five runs. The illustration follows the current Reader \cite[Section~64]{boundaries}.}
\label{fig:blockruns}
\end{figure}
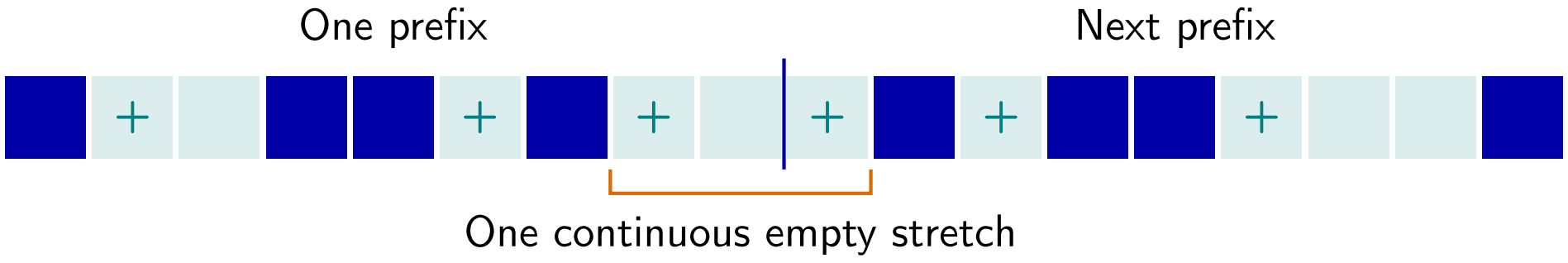

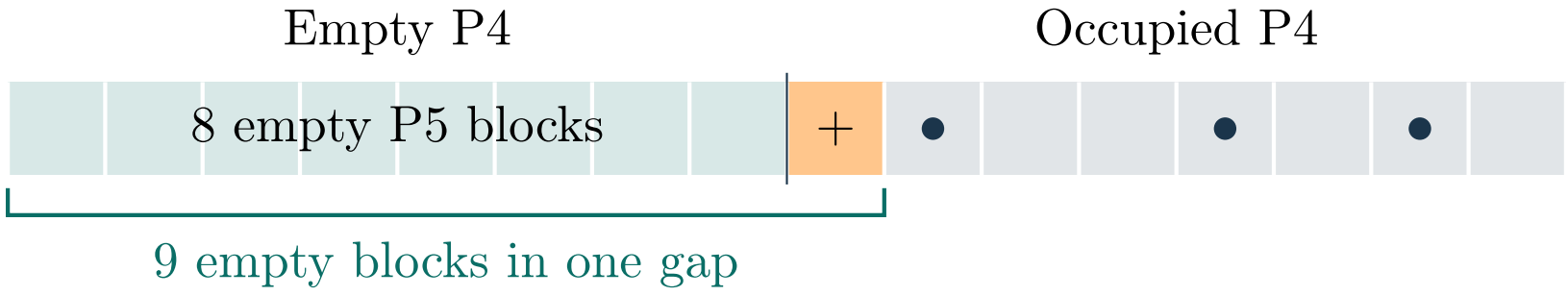
\begin{figure}[!htbp]
\centering
\begin{tikzpicture}[x=.67cm,y=.64cm]
\definecolor{inkcb}{RGB}{27,53,75}
\definecolor{tealcb}{RGB}{10,110,102}
\fill[tealcb!16] (0,0) rectangle (8,1);
\fill[orange!45] (8,0) rectangle (9,1);
\fill[inkcb!13] (9,0) rectangle (16,1);
\foreach \x in {0,...,16} {\draw[white,line width=.8pt] (\x,0)--(\x,1);}
\draw[inkcb] (8,-.10)--(8,1.10);
\node[font=\small] at (4,1.54) {Empty P4};
\node[font=\small] at (12,1.54) {Occupied P4};
\node[font=\small] at (4,.50) {8 empty P5 blocks};
\node[font=\small] at (8.5,.5) {$+$};
\foreach \x in {9.5,12.5,14.5} {\fill[inkcb] (\x,.5) circle (2.2pt);}
\draw[tealcb,thick] (0,-.14)--(0,-.43)--(9,-.43)--(9,-.14);
\node[font=\small,text=tealcb] at (4.5,-.96) {9 empty blocks in one gap};
\end{tikzpicture}
\caption{Schematic example of an empty four-letter block adjacent to the empty leading portion of an occupied block. Each small box spans $7!=5,040$ ranks. Both stretches contribute to the same long gap \cite[Section~66]{boundaries}.}
\label{fig:edgeextension}
\end{figure}

\begin{figure}[!htbp]
\centering
\begin{tikzpicture}[x=.57cm,y=.64cm]
\foreach \x in {0,9} {
 \draw[black!55] (\x,0) rectangle +(8,1);
}
\foreach \l/\r in {1/5.68,11/15.68} \fill[blue!12] (\l,.03) rectangle (\r,.97);
\foreach \x in {1,2,5,11,14,15} \fill[blue!48!black] (\x,.03) rectangle +(.68,.94);
\draw[blue!48!black,<->,thick] (5.68,-.32)--(11,-.32) node[midway,below]{\small protected gap};
\node[above] at (4,1){\small earlier prefix};
\node[above] at (13,1){\small next prefix};
\end{tikzpicture}
\caption{Schematic outer-edge relaxation for two distinct four-letter blocks. Dark sections represent the surviving six-letter slots and pale regions the relaxed bands; filling the interior cannot eliminate the protected gap between the facing outer edges \cite[Section~84]{boundaries}.}
\label{fig:outeredges}
\end{figure}
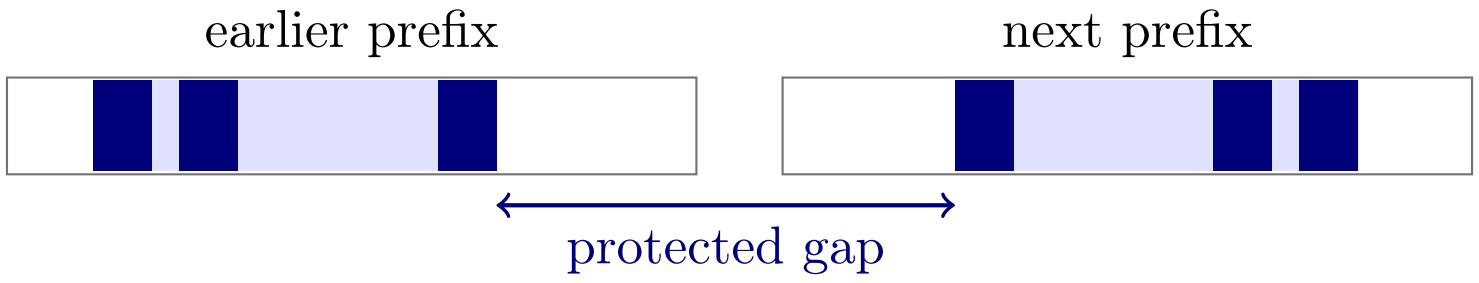
\paragraph{Application to the four rectangles.}
Write $P_6(\C)$ for the distinct six-letter beginnings of the
first-appearance words in Section~2. The corpus count and finite support
were checked in a separate geometric replay, documented in the
current release \cite{boundaries}. In a post hoc comparison we found
\[
 |\C|=14{,}153,\qquad |P_6(\C)|=11{,}014,\qquad
 P_6(\C)\subseteq\mathcal A_X .
\]
Membership in this last set is independent of the alphabet. Thus every
rank set of the actual words lies in its corresponding $I_\pi$ and
the theorem applies. This comparison verifies containment for the
specified family. Reconstructing how that family was obtained from
geometric search would require separate evidence.

\paragraph{Scope of the selection.}
The 193 exclusions were selected retrospectively.
The published inputs fix the two lists. The computation checks the
resulting bound without reconstructing the selection process.
The success of the all-order verifier
does not establish a minimum number of exclusions, random selection
performance, or attainment of the displayed lower bound. The free
configurations include sets of ranks that cannot arise from tilings.

\subsection{Certifying one order by selected intervals}\label{sec:selective}
The previous bound holds simultaneously for all orders. For one
known order we can ask a different question. Can we certify the
exact share without listing all the gaps? An occupied rank will
be called an \emph{anchor} when a tiling witnesses its word.

\begin{theorem}[Selective interval certificate]\label{thm:selective}
Fix a cyclic order of $N$ distinct occupied ranks, a quota
$0<q\le N$ and a threshold $\tau>0$. Let $d$ be the cyclic spacings
of a nonempty subset of anchors. Let $C$ be any collection of
distinct arcs between occupied ranks with certified empty interiors.
For $0\le w_c\le1$ and $\sum_{c\in C}w_c\le q$,
\[
 \sum_{c\in C}w_c |c| \ \le\ T_q(g)
 \le\ q\tau+H_d(\tau),\qquad H_d(\tau)=\sum_i(d_i-\tau)_+ .
\]
If every anchor spacing longer than $\tau$ is certified empty
inside, then $H_d(\tau)=H_g(\tau)$. The upper bound is then exact
if and only if the number of true gaps strictly above $\tau$ is
at most $q$ and the number at least $\tau$ is at least $q$.
\end{theorem}
\begin{proof}
Each certified arc is a true gap. Extend its assigned weights
to a full quota using the spare capacity of all gaps and apply
\eqref{eq:top}. For the upper bound, each missing rank splits a
spacing, and for $u,v\ge0$,
\[
 (u-\tau)_++(v-\tau)_+\le(u+v-\tau)_+ .
\]
Thus $H_g(\tau)\le H_d(\tau)$. Only spacings longer than $\tau$
can contribute. If all such spacings are true gaps, equality of
the two sums follows. The stated counts are precisely the cutoff
condition for the minimum in \eqref{eq:top}.
\end{proof}

An interval query can therefore focus on open arcs longer than
$\tau$. A tiling inside an arc splits it at a new anchor. An
exhaustive refutation certifies that arc as a gap. A timeout leaves
it unresolved. Arcs of length $\tau$ may still require checks to
meet the quota. This procedure gives no runtime guarantee.

\begin{corollary}[One previously known alphabet]\label{cor:joint}
With $N=14{,}153$ supplied separately, the order
$\pi=\mathtt{746b03a92518}$ has $5T_{N/5}(g)=1{,}926{,}620{,}454$.
\end{corollary}
\begin{proof}
Use $\tau=39{,}178$. The interval certificates \cite[Appendix~CV]{boundaries} give
$2{,}830$ distinct gaps longer than $\tau$ of total length
$385{,}300{,}584$, and one further gap of length $\tau$.
They include the closing gap of length $779{,}337$.
For the upper bound, $6{,}810$ distinct witnessed ranks give
$H_d(\tau)=274{,}426{,}844$. Theorem~\ref{thm:selective} yields
\begin{align*}
 5T_{N/5}(g)&\ge 5\cdot385{,}300{,}584+3\tau=1{,}926{,}620{,}454,\\
 5T_{N/5}(g)&\le 14{,}153\,\tau+5\cdot274{,}426{,}844=1{,}926{,}620{,}454 .
\end{align*}
\end{proof}
The alphabet and target intervals were selected retrospectively.
This calculation verifies the value at that order. Optimality
over alphabets is the separate result in Theorem~\ref{thm:exact}.

\begin{figure}[!htbp]
\centering
\includegraphics[width=.99\linewidth]{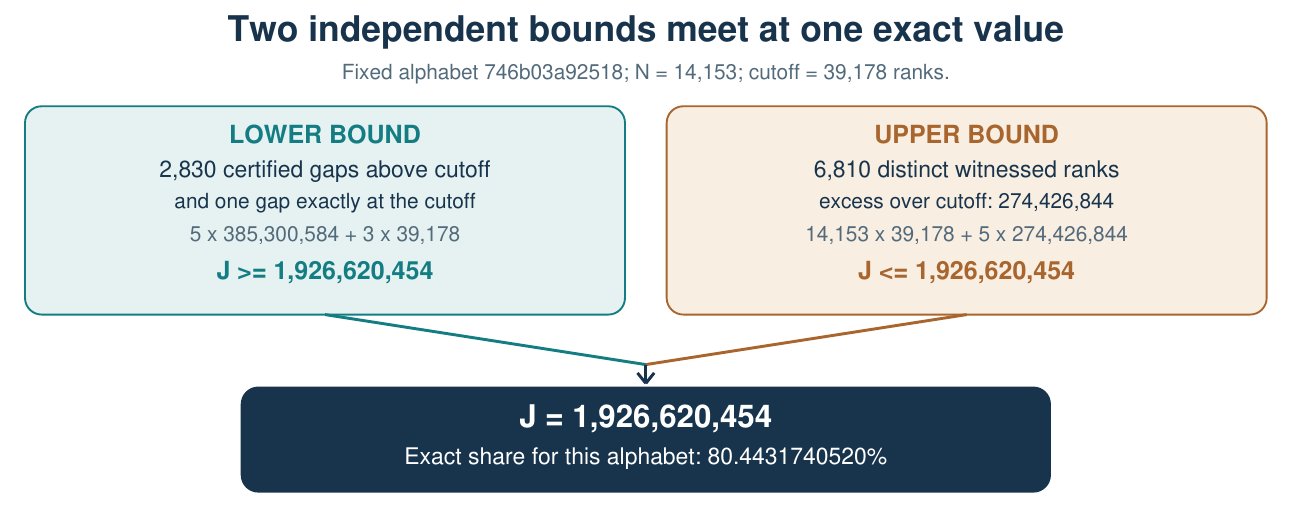}
\caption{The two-sided selective-interval certificate for the previously known minimizing order. The lower side uses 2,831 certified gaps; the upper side uses 6,810 witnessed ranks and their excess above the cutoff. Both give the same scaled integer objective $J=5T_{N/5}(g)$, conditional on the independently established count $N$. The equality certifies this order, not the full all-order optimum.}
\label{fig:matchedbounds}
\end{figure}

Figure~\ref{fig:matchedbounds} summarizes why the two estimates meet exactly.
\section{Order coherence and perturbations}\label{sec:order}
\begin{example}[A cycle of three comparisons]
For $\{abc,bca,cab\}$ under $a<b<c$, the ranks are $0,3,4$,
with cyclic gaps $3,1,2$. To occupy the first slot in each
two-rank block would require $b<c<a<b$. Occupying all last slots
requires the reverse cycle. A local choice in each row can place
the words at $0,2,4$. The largest share falls from $1/2$ to $1/3$,
and the fractional upper fifth from $30\%$ to $20\%$.
The same unlabelled tree with words $\{abc,bac,cab\}$ already
has ranks $0,2,4$ in the common alphabet.
\end{example}
\begin{center}
\begin{tikzpicture}[x=.85cm,y=.62cm,font=\small]
\foreach \i in {0,...,5}{
 \node[above] at (\i,0.34) {\i};
 \foreach \j in {0,-1}{\draw[gray!55] (\i-.5,\j-.38) rectangle (\i+.5,\j+.38);}
}
\foreach \i in {0,3,4}{\fill[blue!75!black] (\i,0) circle(2.5pt);}
\foreach \i in {0,2,4}{\fill[teal!85!black] (\i,-1) circle(2.5pt);}
\foreach \i in {1.5,3.5}{\draw[thick] (\i,-1.38)--(\i,.38);}
\node[left] at (-.6,0) {Common alphabet};
\node[left] at (-.6,-1) {Local orders};
\node[right] at (5.7,0) {gaps $3,1,2$};
\node[right] at (5.7,-1) {gaps $2,2,2$};
\end{tikzpicture}
\end{center}
For orders on all $k$-subsets, $k\ge3$, it suffices to require agreement
on the intersections of sets differing by one replacement. Sets containing
a given pair are connected by replacements preserving the pair, and every
triple belongs to some set. The resulting pair orientations are therefore
transitive. At $k=2$ the cycle in the example escapes this test.

\paragraph{A radius for the real support.}
Swap two adjacent fourth-letter blocks of width $W=8!$, carrying
their marks with them. Internal gaps persist. For two occupied
blocks let $d,e$ be the second block's left and right margins minus
the corresponding first margins. The three affected gaps change by
$d,-d-e,e$. Their positive changes sum to at most $2(W-1)$.
If the exterior contains no marks, the two outside changes merge,
which cannot increase that sum. With one empty block the changes
are $\pm W$ or cancel, and with two empty blocks the cost is zero.
By \eqref{eq:top}, either sign of the change in $T_q$ is bounded by
the positive sum. This argument permits successive swaps affecting
the same seams.

For the unchanged $14{,}153$ real words, Theorem~\ref{thm:exact}
therefore guarantees at least $80\%$ after any 26 such local swaps,
since $26\cdot5\cdot80{,}638\le1{,}926{,}620{,}454-4R$.
A swap shared by the six rows of a set costs at most
six local swaps. These radii are sufficient and allow encodings that
no longer arise from an alphabet.
\paragraph{When several boundary arcs share one gap.}\label{sec:transport}
If an allowed block is vacant, several arcs between successive
envelopes can lie in a single true gap. For disjoint arc interiors,
assign the gap the maximum of their weights. Its weighted length
dominates the sum of the weighted arc lengths. The total assigned
weight can only decrease. The unused quota fits in the remaining
capacity of the original gaps. This gives another way to see why
vacancies do not invalidate the boundary certificate.

\section{Reproducibility and scope}\label{sec:xreplay}
The materials for this paper are in version 2.6.45 \cite{boundaries}.
The \emph{Reader Edition} (63 pages) illustrates the construction.
The \emph{Evidence Companion} has three parts of 68, 109 and 30 pages.
In Part~03, Appendix~CU, \emph{The X193 boundary certificate}
(pp.~177--180), concerns all alphabets. Appendix~CV,
\emph{Selected intervals for one order} (pp.~180--182), checks
Corollary~\ref{cor:joint} for one alphabet. These are printed page numbers.

Extract \texttt{Pentomino\_Pareto\_2.6.45\_Verification.zip} into an
empty directory. The root \texttt{README.md} gives the commands and
terms of use. Each folder has its own manifest and \texttt{verify.py}.
Keep outputs outside both folders.

\paragraph{Two checks with separate inputs.}
For the fixed-family calculation the only data files are
the two lists in \texttt{X193/input/}, namely \texttt{Cstar.txt} and
\texttt{X193.txt}. Sort distinct ASCII prefixes,
join with LF and omit the terminal LF. The independent verifier
checks both SHA-256 digests and the digest of their set difference.
It receives neither the complete word list nor the earlier numerical
class bounds. The post hoc inclusion check uses the archived words
separately. It did not drive the selection of the exclusions.

\paragraph{Checking the application.}
The current deposit \cite{boundaries} is the entry point for verification.
Its \texttt{X193/README.md} describes the geometric replay and the
separate containment test, including their inputs and expected results.
The script \texttt{X193/containment.py} checks the reference digests,
permutation format, distinctness and first six symbols.
Of the 11,014 distinct prefixes, none lies outside $C^*$ and none belongs
to $X_{193}$. The reference word list and earlier geometric replay
archives are not bundled in this deposit. Thus the two new certificates
can be checked from the current files, but independent verification of
the corpus count and containment requires the separate geometric evidence
identified in the instructions. Neither procedure independently generates
the new outer family.

\paragraph{Checking every alphabet.}
For each of the 66 ordered endpoint pairs with first label below
last in the bookkeeping order, assign six distinct labels to the
remaining three positions at each end. The unused four labels
appear in increasing order in the key. A separate inverse index
uses mixed radices $10,9,8,7,6,5$. Each of the 9,979,200 indices
must be assigned exactly once. Direct evaluation additionally
requires all 24 inversion ranks of the middle permutation exactly
once. Reflection accounts for the opposite orientation.
Synthetic controls reject missing, repeated or overlapping assignments.

All decisions use integer arithmetic. Lexicographic ranking is a
bijection on the $12!$ permutations, so distinct words have distinct
integer ranks. The quota stays fixed even when the envelope is
filled. Multiplying by five gives weights $5$ on the first 2,830
gaps and $3$ on the next.
For each direct order the independent checker ranks a candidate by
counting smaller unused symbols. Integer division by 56 gives its
four-letter address. The checker retains the extremes, verifies
positivity and closure, and compares the top sum with
\[
 Nt+5\sum_i (D_i-1-t)_+
\]
at the 2,831st largest $D_i-1$. The rank scorer was implemented independently of the earlier
search. Both arithmetic checks use the same ranked gaps. A separate
project review of the arithmetic on all 9,979,200
saved class records checked the 57 trials and the tail line without
discrepancies. This audit reused the recorded sector aggregates.
It did not repeat the ranking calculation.

\paragraph{Checking the selected intervals.}
For Corollary~\ref{cor:joint} the count is a separate input
documented in the current release \cite{boundaries}.
The archived support identified the targets.
For each of the $2{,}831$ arcs, check both endpoint tilings and
partition the open interior into maximal prefix intervals, splitting
at rank zero where needed. Check adjacency, disjointness and exact
coverage. On each board, place successive prefix pieces over the
first uncovered cell in every possible way. For each distinct residual
state, replay the recorded exact-cover tree by expanding every legal
row of its specified column. Every branch must end in a contradiction.
This part of the check requires shapes and proofs, without a word list.

For the upper bound the package supplies 6,810 tilings.
Check each grid, its first-appearance word and its rank, then check
the union for duplicates and the cyclic sum for closure. In
\texttt{Selected\_Intervals}, run \texttt{python -IBS verify.py}.
This checks the grids and replays the refutations for the selected
arcs. The count and the minimum over all alphabets are separate results.

\paragraph{Running the all-order check.}
In \texttt{X193}, the same short command checks local proofs and
arithmetic on the reported results. The 206 residual systems include
8,624 conditional deletions. Using these contradictions to exclude
prefixes geometrically would require complete initial domains.
The application in Section~\ref{sec:results} uses containment instead.
To regenerate the class records, follow \texttt{X193/README.md}
and run \texttt{python -IBS run\_local.py -{}-full ../X193-run}
from that folder. The quick check alone cannot establish coverage.

\paragraph{Conclusion.}
For this fixed family and count, four-letter block boundaries alone
certify more than $80\%$ for the longest fifth. All ranks between
each pair of outer edges may be used. The earlier finite minimum
for the actual words is $80.4431740520\ldots\%$ \cite{boundaries}.
At one known alphabet, selected empty intervals and witnessed
ranks suffice to recover that share exactly. The all-order bound
and this fixed-order check leave open why the minimum lies close
to $80\%$ and how typical that concentration is.
Theorem~\ref{thm:sharp} concerns attainment for freely placed points.

\paragraph{Acknowledgments and computational assistance.}
AI tools assisted with mathematical exploration, code, checking and
exposition. The author is responsible for the claims.
\begingroup
\small
\pdfbookmark[1]{References}{references}

\endgroup
\end{document}